\documentclass[12pt, reqno]{amsart}
\usepackage{amsmath, amsthm, amscd, amsfonts, amssymb, graphicx, color, mathrsfs,enumitem}
 \usepackage{multirow}
 \usepackage{microtype}
\usepackage[all]{xy}
\usepackage{slashed}
\usepackage{tkz-euclide}
\usetikzlibrary{patterns}
\usepackage{soul}
\usepackage{cancel}
\usepackage{ulem}
\usepackage{mathtools}% http://ctan.org/pkg/mathtools
\usepackage{xcolor}
\usepackage[T1]{fontenc}
\usepackage[utf8]{inputenc}
\newtheorem{theorem}{Theorem}[section]
\newtheorem{lemma}[theorem]{Lemma}

\newtheorem{proposition}[theorem]{Proposition}

\theoremstyle{definition}
\newtheorem{definition}[theorem]{Definition}

\theoremstyle{remark}
\newtheorem{remark}[theorem]{Remark}  
\numberwithin{equation}{section}

\newcommand{\R}{\mathbb R}

\begin{document}
\setcounter{page}{1}
\title[Fractional Hermite Heat Equations in Marcinkiewicz Spaces]{Global Well-Posedness of Semilinear Fractional Hermite Heat Equations in Marcinkiewicz Spaces}

\author[V. Kumar]{Vishvesh Kumar}
\address{
Vishvesh Kumar
  \endgraf
  Department of Mathematical Sciences
  \endgraf
Indian Institute of Technology (BHU)
  \endgraf
Varanasi-221 005, India
\endgraf
   {\it E-mail address} {\rm  vishvesh.mat@iitbhu.ac.in}
  }

\author[A. Mishra]{Anurag Mishra}
\address{
  Anurag Mishra:
  \endgraf
  Department of Mathematics, Institute of Science
  \endgraf
  Banaras Hindu University
  \endgraf
   Varanasi-221 005, India
  \endgraf
   {\it E-mail address} {\rm  anuragmishra@bhu.ac.in}
  }
  
\author[A. Pathak]{Ashish Pathak}
\address{
  Ashish Pathak:
  \endgraf
  Department of Mathematics, Institute of Science
  \endgraf
  Banaras Hindu University
  \endgraf
   Varanasi-221 005, India
   \endgraf
  {\it E-mail address} {\rm  ashishpathak@bhu.ac.in}
  }



\date{\today}
\thanks{Corresponding author: Anurag Mishra, anuragmishra@bhu.ac.in}  
% TODO: add the name of the corresponding author
\begin{abstract}
In this paper, we investigate the Cauchy problem for a semilinear
heat equation driven by the fractional Hermite operator
\[
\mathcal{H}^{\beta}:=(-\Delta+|x|^2)^\beta,
\qquad \beta\in(0,1],
\]
with a power-type nonlinearity, given by
\[
\partial_t u+\mathcal{H}^{\beta}u=|u|^{m-1}u,
\quad   (t,x)\in(0,\infty)\times\mathbb{R}^d,\, m>1.
\]
We develop a well-posedness theory for initial data in critical Marcinkiewicz spaces \(L^{(p,\infty)}(\mathbb{R}^d)\), where
\(
p=\frac{d}{2\beta}(m-1),
\) for every power $m$ above the Fujita exponent $1+\frac{2\beta}{d}$, thereby accommodating singular profiles outside the corresponding Lebesgue spaces. The main tool is a family of sharp smoothing estimates for the fractional Hermite semigroup on Lorentz spaces, which we obtain from interpolation theory and a comparison with the fractional heat kernel. Under an additional condition on $m$, a Yamazaki-type inequality derived from these estimates yields uniqueness in a larger class and continuous dependence on the initial data.

Furthermore, we discuss the regularity and decay properties of solutions. We also show that the solutions preserve nonnegativity and symmetry of the initial data. Finally, we prove that small solutions decay exponentially in time at the optimal rate given by the bottom of the spectrum of $\mathcal H^\beta$; this is an effect of the confining potential which has no counterpart for the fractional Laplacian.
\end{abstract}

\maketitle
\section{Introduction and Main Results}\label{Mar:tdmlgfd}
We consider the following Cauchy problem:
\begin{equation}\label{MSS:3:(4)}
\begin{cases}
\partial_t u+\mathcal{H}^{\beta}u
=|u|^{m-1}u,
& (t,x)\in(0,\infty)\times\mathbb{R}^{d},\\[2mm]
u(0,x)=u_0(x),
& x\in\mathbb{R}^{d},
\end{cases}
\end{equation}
where \(d\geq 1\), \(0<\beta\leq 1\), and \(m>1\). Here, $\mathcal{H}$ stands for the standard Hermite operator,
commonly referred to as the quantum harmonic oscillator on
$\mathbb{R}^d$, and is defined by
\[
\mathcal{H}:=-\Delta+|x|^2,
\]
where $\Delta$ denotes the Laplacian on $\mathbb{R}^d$.

The operator \(\mathcal{H}\) is self-adjoint and strictly positive on \(L^2(\mathbb R^d)\); its spectrum is \(\{2k+d:k\in\mathbb N\cup\{0\}\}\). Its fractional power \(\mathcal{H}^\beta\) is defined through the spectral theorem. We denote by \(\{S_{\mathcal{H}}^{\beta}(t)\}_{t\geq 0}\) the semigroup generated by \(-\mathcal{H}^{\beta}\), where
\(
S_{\mathcal{H}}^{\beta}(t)=e^{-t\mathcal{H}^{\beta}}.
\)

The Hermite operator plays a fundamental role in mathematical physics, particularly as the operator associated with the quantum harmonic oscillator. Its eigenfunctions, known as Hermite functions, constitute an orthonormal basis of \(L^2(\mathbb{R}^d)\) and provide the foundation for the corresponding theory of Hermite expansions in harmonic analysis \cite{ST1993}. The Hermite operator possesses a rich spectral theory. In particular, Koch and Tataru established sharp \(L^p\)-estimates for its eigenfunctions \cite{Koch2005}. For $0<\beta<1$, the fractional powers \(\mathcal{H}^\beta\) are nonlocal operators of order \(2\beta\), incorporating both the long-range interactions of the fractional Laplacian and the confinement of the potential. Fractional powers of the Hermite operator have attracted considerable attention. Previous studies have addressed extension problems and Harnack-type inequalities \cite{StingaTorrea2010}, as well as fixed-time bounds for the corresponding heat semigroup \cite{DGB.2023}; see also \cite{thangavelu2024}.

We begin by recalling the well-posedness theory in Lebesgue spaces for the classical semilinear heat equation
\[
u_t=\Delta u+f(u).
\]
For nonlinearities of power type, this theory was developed in the works of Weissler \cite{Weissler1979,weissler1980local,weissler1981}. In particular, assuming that $f(0)=0$ and $|f(u)-f(v)|\lesssim |u-v|\,(|u|^{m-1}+|v|^{m-1})$ with $m>1$, he established local well-posedness in $L^q(\mathbb R^d)$ whenever $q\geq q_c:=d(m-1)/2$ and $q>1$. For the model nonlinearity $f(u)=|u|^{m-1}u$, he also showed that for $1\leq q<q_c$ there exist nonnegative initial data in $L^q(\mathbb R^d)$ for which no local nonnegative solution exists. Initially, uniqueness was established only within a restricted class of solutions satisfying additional space--time bounds; Brezis and Cazenave \cite{brezis1996nonlinear} subsequently proved unconditional uniqueness in $C([0,T];L^q(\mathbb R^d))$ under suitable restrictions on $q$. Related contributions, including the critical case $q=q_c$, can be found in Giga \cite{Giga1986}, while non-uniqueness phenomena were investigated by Haraux and Weissler \cite{haraux1982non}. A comprehensive characterisation of local existence in Lebesgue spaces was established by Laister, Robinson, Sierż\k{e}ga and Vidal-L\'opez \cite{AIHP2016}. Further advances concerning well-posedness in $L^1$ were obtained by Laister and Sierż\k{e}ga \cite{LaisterSierzega2020}; see also \cite{LaisterSierzega2021,RobinsonSierzega2013}.

As regards the global behaviour of solutions, the study was initiated by Fujita \cite{Fujita1966} for $f(u)=u^{m}$. He identified the critical exponent $m_F=1+2/d$: if $1<m<1+2/d$, every nonnegative nontrivial solution blows up in finite time, whereas if $m>1+2/d$, global solutions exist for sufficiently small initial data. The critical case $m=1+2/d$, in which blow-up again occurs, was resolved by Hayakawa \cite{Hayakawa1973} for $d=1,2$, and subsequently by Kobayashi, Sirao and Tanaka \cite{KST1977} in arbitrary dimensions. For equations involving the fractional Laplacian $(-\Delta)^\beta$, Sugitani \cite{Sugitani1975} established the corresponding critical exponent $1+2\beta/d$. Further accounts of these developments and related topics are available in the monographs \cite{cazenave1990introduction,Henry,Hu,Pao,QS}.

Turning to the harmonic oscillator, we note that an explicit representation of the Hermite semigroup $e^{-t\mathcal{H}}$ is provided by Mehler's formula \cite{ST1993}. In a different direction, Bhimani, Manna, Nicola, Thangavelu and Trapasso \cite{bhimani2021Adv} employed phase space techniques to investigate the Hermite semigroup and established applications to global well-posedness in modulation spaces. In subsequent work, the same authors derived sharp fixed-time $L^p$--$L^q$ estimates for the fractional Hermite semigroup \(e^{-t\mathcal{H}^{\beta}}\), including its exponential decay as time tends to infinity, and applied them to nonlinear fractional heat equations \cite{DGB.2023}. Related estimates in modulation spaces were also obtained by Cordero \cite{cordero2021PsDO}. See also Cardona, Chatzakou, Delgado, Kumar and Ruzhansky \cite{CCDKR2025} for anharmonic oscillators of the form $(-\Delta)^\ell+|x|^{2k}$. 
\begin{sloppypar}
In \cite{BMM}, Bhimani, Majdoub and Manna developed a local and global well-posedness theory in Orlicz spaces \(L_\Phi(\mathbb R^d)\) and their Morse--Transue subspaces \(M_\Phi(\mathbb R^d)\). They also established a smoothing estimate for the semigroup associated with the fractional operator $\bigl(-\Delta+\varrho|x|^2\bigr)^\beta$, where $\varrho>0$, acting between arbitrary pairs of Orlicz spaces. A notable feature of their result is that the constant in the estimate is independent of the choice of these spaces. Moreover, the estimate reflects the sharp exponential rate $\lambda_\beta=(d\sqrt{\varrho}\,)^\beta$ for large times. As a consequence of their smoothing estimate, they also obtained the following Lebesgue estimates for \(S_{\mathcal{H}}^\beta\).
\end{sloppypar}

Let \(1\leq q\leq r<\infty\). Then
\begin{equation}\allowdisplaybreaks
\label{Marcin:FHO:BPMJH}
\|S_{\mathcal{H}}^\beta(t)\varphi\|_{L^r}
\leq
C t^{-\frac{d}{2\beta}\left(\frac{1}{q}-\frac{1}{r}\right)}
\|\varphi\|_{L^q},
\qquad t>0,\quad \varphi\in L^q(\mathbb R^d).
\end{equation} 
Before stating our results, we explain the choice of the critical exponent. Problem \eqref{MSS:3:(4)} is not scale invariant, owing to the presence of the quadratic potential \( |x|^2 \). Consider the companion fractional heat equation
\begin{equation}\label{fHTEs}
\begin{cases}
\partial_t u + (-\Delta)^{\beta}u
= |u|^{m-1}u,\\
u(0,x)=u_0(x),
\end{cases}
\qquad (t,x)\in (0,\infty)\times\mathbb{R}^d.
\end{equation}
Unlike \eqref{MSS:3:(4)}, equation \eqref{fHTEs} possesses a scaling invariance. More precisely, for any \(\lambda>0\), define the scaling transformation
\[
u_{\lambda}(t,x)
=\lambda^{\frac{2\beta}{m-1}}
u(\lambda^{2\beta}t,\lambda x),
\qquad
u_{0,\lambda}(x)
=\lambda^{\frac{2\beta}{m-1}}u_0(\lambda x).
\]
If \(u\) is a solution of \eqref{fHTEs} corresponding to the initial datum \(u_0\), then \(u_\lambda\) is also a solution of \eqref{fHTEs} with initial datum \(u_{0,\lambda}\).
Since $\|u_{0,\lambda}\|_{(p,q)}=\lambda^{\frac{2\beta}{m-1}-\frac{d}{p}}\|u_0\|_{(p,q)}$, the norms of $L^p(\mathbb{R}^d)$ and of $L^{(p,\infty)}(\mathbb{R}^d)$ are invariant under this scaling exactly when
\begin{eqnarray}\label{mar:supqkah}
p=p_c^\beta:=\frac{d}{2\beta}(m-1).
\end{eqnarray}
Although \eqref{MSS:3:(4)} itself is not scale invariant, the potential $|x|^2$ is a lower-order perturbation at small scales, so the local (small-time, short-distance) behaviour of \eqref{MSS:3:(4)} is expected to be governed by \eqref{fHTEs}. This leads to the following terminology for problem \eqref{MSS:3:(4)}:
\begin{equation*}
\begin{cases}
\text{\(L^p\)-supercritical}, & 1\leq p<p_c^\beta,\\[2pt]
\text{\(L^p\)-critical}, & p=p_c^\beta,\\[2pt]
\text{\(L^p\)-subcritical}, & p>p_c^\beta.
\end{cases}
\end{equation*}

In this paper, by working in the framework of Marcinkiewicz
spaces, we consider a broader class of initial data, which
includes singular profiles that belong to no Lebesgue space,
such as the scale-invariant profile $u_0(x)=c\,|x|^{-2\beta/(m-1)}$, and we establish the
existence of global solutions for small data. More precisely, we provide sufficient
conditions for the existence and uniqueness of mild solutions to
\eqref{MSS:3:(4)} with initial data in the critical
Marcinkiewicz space $L^{(p,\infty)}(\mathbb{R}^{d})$, where $p=p_c^\beta$ is given by \eqref{mar:supqkah}.
Our first main result, Theorem \ref{thm:fullrange}, covers the full range $p>1$, that is, every $m$ above the Fujita exponent $1+\frac{2\beta}{d}$, in every dimension $d\geq1$. In Theorem \ref{mar:cskh} we assume in addition that $d>2\beta$ and $m>\frac{d}{d-2\beta}$, which is equivalent to $p>m$; this guarantees that $|u|^{m-1}u\in L^{(p/m,\infty)}$ with $p/m>1$, which is needed for the duality arguments, and it yields uniqueness in the whole ball of $L^\infty((0,\infty);L^{(p,\infty)})$.
Furthermore, we show that the solutions preserve nonnegativity and symmetry of the initial data, and that, owing to the confining potential, they decay exponentially in time at the optimal rate.

We now present the main results of this paper. For the basic
definitions and preliminary required in their formulation,
we refer the reader to Section \ref{Mar:bmtnmfg}.
%%%%%%%%%%%%%%%%%%%%%%%%%%%%%%%%%%%%%%%%%%%%%%%%%%%%%%%%%%%%
In order to study the behavior of the semigroup \(e^{-t\mathcal{H}^{\beta}}\) on Lorentz spaces \(L^{(p,q)}\), we shall
make use of the estimate given in \eqref{Marcin:FHO:BPMJH},
which appears in Remark 3.5 of \cite{BMM}.
\begin{theorem}[Lorentz estimates for $e^{-t\mathcal H^\beta}$]
\label{HO:TTBa}
For \(1<p\leq q<\infty\) and \(1\leq r\leq\infty\), the semigroup
\[
S_{\mathcal{H}}^\beta(t):
L^{(p,r)}(\mathbb R^d)\longrightarrow L^{(q,r)}(\mathbb R^d)
\]
satisfies the following estimate:
\begin{equation}
\label{Marcin:metaphr}
\|S_{\mathcal{H}}^\beta(t)\varphi\|_{(q,r)}
\leq
C t^{-\frac{d}{2\beta}\left(\frac1p-\frac1q\right)}
\|\varphi\|_{(p,r)}, \qquad t>0, \,\varphi\in L^{(p,r)}(\mathbb R^d)
\end{equation}
where \(C>0\) is a constant independent of \(t\).
Moreover, for \(1<p<\infty\), \(g\in L^{(p,\infty)}\), and
\(\varphi\in L^{(p',1)}\), we have
\begin{eqnarray}
\label{HO:THAK}
\langle S_{\mathcal{H}}^\beta(t)g,\varphi\rangle
=
\langle g,S_{\mathcal{H}}^\beta(t)\varphi\rangle.
\end{eqnarray}
\end{theorem}
%%%%%%%%%%%%%%%%%%%%%%%%%%%%%%%%%%%%%%%%%%%%
The proofs of Theorem \ref{HO:TTBa} and of Proposition \ref{prop:LorentzOD} below are given in Section \ref{Marcin:RRHHH}. The desired estimate in \eqref{Marcin:metaphr} is obtained
essentially by exploiting the fact that Lorentz spaces can be
obtained by real interpolation between Lebesgue spaces. When $p<q$, the second Lorentz index can be changed freely, and this is sharp.
\begin{proposition}\label{prop:LorentzOD}
Let $0<\beta\leq1$ and $1\leq r,s\leq\infty$.
\begin{enumerate}
\item[(i)] If $1<p<q<\infty$, then there exists $C>0$ such that
\begin{equation}\label{Marcin:OD}
\|S_{\mathcal{H}}^\beta(t)\varphi\|_{(q,s)}
\leq
C t^{-\frac{d}{2\beta}\left(\frac1p-\frac1q\right)}
\|\varphi\|_{(p,r)}, \qquad t>0,\ \varphi\in L^{(p,r)}(\mathbb R^d).
\end{equation}
In particular, $S_{\mathcal{H}}^\beta(t)$ maps $L^{(p,\infty)}(\mathbb R^d)$ boundedly into $L^{(q,1)}(\mathbb R^d)$.
\item[(ii)] If $1<p=q<\infty$, an estimate $\|S_{\mathcal{H}}^\beta(t)\varphi\|_{(p,s)}\leq C\|\varphi\|_{(p,r)}$ with $C$ independent of $t>0$ holds if and only if $r\leq s$.
\item[(iii)] If $1<q<p<\infty$, no estimate of the form \eqref{Marcin:OD} holds with $C$ independent of $t>0$.
\end{enumerate}
\end{proposition}
Now, to address the triple of questions, namely well-posedness, regularity, and
uniqueness, we first introduce the following function spaces
and recall the notion of a mild solution.
\begin{definition}\label{espX}
Let $X$ consist of jointly measurable functions $f(t,x)$ with finite norm
\[
\|f\|_X:=\sup_{t>0}\|f(t)\|_{(p,\infty)}.
\]
Here sections are identified up to spatial null sets at each $t>0$. In the time-dependent weak Lorentz spaces below, boundedness refers to the displayed time supremum of these sections. The space is complete: from a Cauchy sequence choose a subsequence with summable successive norm differences. On each bounded spatial set the differences are summable in $L^1$ at every fixed time by Lorentz H\"older. Their pointwise series therefore gives a jointly measurable representative of the sectionwise norm limit. The same argument applies with a positive time weight.
In general, we take $p$ to be as defined in \eqref{mar:supqkah}.
\end{definition}
%%%%%%%%%%%%%%%%%%%%%%%%%%%%%%%%%%%%%%%%%%%%%%%%%%%%%%%%%%
\begin{definition}
Let $1<q\leq\infty$ and set
$\alpha=\frac{2}{m-1}-\frac{d}{\beta q}$.
We define the Banach space $X_q$ by
\[
X_q:=\left\{f\in X:
t^{\alpha/2}f\in
L^\infty\bigl((0,\infty);L^{(q,\infty)}(\mathbb{R}^d)\bigr)
\right\},
\]
equipped with the norm
\[
\|f\|_{X_q}:=
\|f\|_X+
\sup_{t>0}t^{\alpha/2}\|f(t)\|_{(q,\infty)}.
\]
\end{definition}
By the Duhamel principle applied to \eqref{MSS:3:(4)},
we introduce the following notion of a mild solution.
\begin{definition}\label{Mar:unzbwn}
For $u_0\in L^{(p,\infty)}$, a global mild solution of the
initial value problem \eqref{MSS:3:(4)} is
a function $u\in X$ satisfying, for every $t>0$, the integral equation
\begin{equation}\label{Mar:mgklb}
u(t)=S_{\mathcal{H}}^\beta(t)u_0
+\int_0^t S_{\mathcal{H}}^\beta(t-s)
|u|^{m-1}\,u(s)\,\mathrm{d}s
=S_{\mathcal{H}}^\beta(t)u_0+E(u)(t),
\end{equation}
where the integral is interpreted by pairing with test functions, and such that $u(t)\to u_0$ as $t\to0^+$ in the sense of
distributions.
\end{definition}
%%%%%%%%%%%%%%%%%%%%%%%%%%%%%%%%%%%%%%%%%%%%
Our first main result provides global solutions for small data in the whole range $p>1$, that is, for every $m$ above the Fujita exponent $1+\frac{2\beta}{d}$ and in every dimension $d\geq1$. Besides the space $X$, it uses an auxiliary time-weighted norm in the spirit of Kato, which also captures the large-time behaviour. This is where the confining potential enters: as observed in \eqref{eq:gap} $\lambda_\beta=d^\beta$ represents the bottom of the spectrum of $\mathcal H^\beta$.
\begin{theorem}[The full range $p>1$]\label{thm:fullrange}
Let $d\geq1$, $0<\beta\leq1$ and $m>1+\frac{2\beta}{d}$, so that $p=\frac{d}{2\beta}(m-1)>1$. Fix $q$ with $\max\{p,m\}<q<mp$, let $\frac{\alpha}{2}=\frac{d}{2\beta}\left(\frac1p-\frac1q\right)$, and set
\[
\|u\|_{Z}:=\sup_{t>0}\,\min\{t,1\}^{\alpha/2}\,e^{\lambda_\beta t}\,\|u(t)\|_{(q,\infty)} .
\]
Then there exist $\delta>0$, $\varepsilon_Z>0$ and $C>0$ such that, for every $u_0\in L^{(p,\infty)}(\mathbb R^d)$ with $\|u_0\|_{(p,\infty)}<\delta$, the following hold.
\begin{enumerate}
\item[(i)] Problem \eqref{MSS:3:(4)} has a global mild solution $u$ with $\|u\|_Z\leq C\|u_0\|_{(p,\infty)}$, which is unique among mild solutions satisfying $\|u\|_Z\leq2\varepsilon_Z$.
\item[(ii)] $u\in L^\infty\bigl((0,\infty);L^{(p,\infty)}(\mathbb R^d)\bigr)$, $u(t)\to u_0$ in the sense of distributions as $t\to0^+$, and
\begin{equation}\label{eq:expdecay}
\|u(t)\|_{(p,\infty)}\leq Ce^{-\lambda_\beta t}\|u_0\|_{(p,\infty)},\qquad t>0.
\end{equation}
\item[(iii)] If $u_0\geq0$, then $u\geq0$; if moreover $u_0\not\equiv0$, then $\|u(t)\|_{(p,\infty)}\geq c\,e^{-\lambda_\beta t}$ for some $c>0$ and all $t>0$. In particular, the decay rate in \eqref{eq:expdecay} is optimal.
\end{enumerate}
\end{theorem}
\begin{remark}\label{rem:nodecay}
No decay of this kind is possible for the scale-invariant problem \eqref{fHTEs}. Indeed, suppose that small mild solutions of \eqref{fHTEs}, in the scale-invariant small ball defined by $\sup_{t>0}t^{\alpha/2}\|u(t)\|_{(q,\infty)}$, satisfied $\|u(t)\|_{(p,\infty)}\leq \phi(t)\|u_0\|_{(p,\infty)}$ for some function $\phi$ with $\phi(t)\to0$ as $t\to\infty$. Since $\|u_{0,\lambda}\|_{(p,\infty)}=\|u_0\|_{(p,\infty)}$ and $\|u_\lambda(t)\|_{(p,\infty)}=\|u(\lambda^{2\beta}t)\|_{(p,\infty)}$, uniqueness in the small ball would give
\[
\|u(\lambda^{2\beta}t)\|_{(p,\infty)}\leq\phi(t)\|u_0\|_{(p,\infty)}\qquad\text{for all }\lambda>0.
\] Letting $\lambda\to0$ and using the weak-$*$ lower semicontinuity of the norm together with $u(s)\to u_0$ in the sense of distributions, we would obtain $\|u_0\|_{(p,\infty)}\leq C\phi(t)\|u_0\|_{(p,\infty)}$ for every $t>0$, which forces $u_0=0$. Thus the exponential decay in Theorem \ref{thm:fullrange} is a genuine confinement effect. For Orlicz-space data, exponential decay at the same rate was obtained in \cite{BMM}.
\end{remark}
In Theorem \ref{thm:fullrange}, uniqueness holds only among solutions that are small in the auxiliary norm $\|\cdot\|_Z$. Under the additional assumption $p>m$, a duality argument based on a Yamazaki-type inequality gives considerably more: uniqueness in the whole ball of $X$, continuous dependence in $X$, persistence of additional integrability, and uniqueness in a natural class without smallness.
\begin{theorem}\label{mar:cskh}
Let $d>2\beta$, $m>\frac{d}{d-2\beta}$, and let $p$ be as in \eqref{mar:supqkah}, so that $1<m<p<\infty$. Then the following assertions hold.
\begin{enumerate}
\item[(a)] \textbf{Global well-posedness.}
There exists a sufficiently small $\delta_p>0$ such that, whenever
$\|u_0\|_{(p,\infty)}<\delta_p$, the problem \eqref{MSS:3:(4)} admits a global mild solution $u\in X$, which is unique in the ball $B_X(2\varepsilon)$
(where $\varepsilon>0$ will be specified later). Furthermore, if $u$ and $v$ are mild solutions in $B_X(2\varepsilon)$ corresponding to initial data $u_0$ and $v_0$, respectively, with
$\|u_0\|_{(p,\infty)}<\delta_p$ and $\|v_0\|_{(p,\infty)}<\delta_p$, then
\begin{equation}\label{contdep}
\sup_{t>0}\|u(t)-v(t)\|_{(p,\infty)}
\leq
\frac{C'}{1-2^m C_p\varepsilon^{m-1}}
\|u_0-v_0\|_{(p,\infty)},
\end{equation}
where $C'$ is the constant in \eqref{Marcin:metaphr} with $q=p$, $r=\infty$, and $C_p$ is a common constant for the size and difference estimates for $E$ in $X$.

\item[(b)] \textbf{Regularity.}
\begin{enumerate}
\item[(i)] Assume that
\(
u_0\in L^{(p,\infty)}(\mathbb{R}^d)
\cap L^{(q,\infty)}(\mathbb{R}^d),
\)
where
\(
\frac{d}{d-2\beta}<q<\infty.
\)
Assume also that $\|u_0\|_{(p,\infty)}<\delta_{p,q}$, where $0<\delta_{p,q}\leq\delta_p$ is sufficiently small for this $q$; no smallness of $\|u_0\|_{(q,\infty)}$ is required. Then
\[
u\in L^\infty\bigl((0,\infty);
L^{(p,\infty)}(\R^{d})
\cap L^{(q,\infty)}(\R^{d})\bigr).
\]
In addition, $u\in L^\infty\bigl((0,\infty);L^r(\R^{d})\bigr)$ for every $r$ strictly between $p$ and $q$.
\item[(ii)] For every $q$ satisfying $\frac{d(m-1)}{2\beta}<q<\frac{dm(m-1)}{2\beta}$, there exists a $\delta_q\in(0,\delta_p)$ such that, whenever $\|u_0\|_{(p,\infty)}<\delta_q$, the corresponding solution $u(t)$ belongs to the space $X_q$.  
\end{enumerate}
\item[(c)] \textbf{Decay estimates.}
Under the assumptions of Theorem \ref{mar:cskh}(b)(ii), let $u_0\in L^{(p,\infty)}\cap L^{(w,\infty)}$, where $\frac{d}{d-2\beta}<w<\infty$, and $\|u_0\|_{(p,\infty)}<\delta_{p,w}$ as in part (b)(i), so that $u\in L^\infty\bigl((0,\infty);L^{(w,\infty)}(\mathbb R^d)\bigr)$. If $w\leq r<\infty$
satisfies
\(
\frac{1}{w}+\frac{m-1}{q}-\frac{1}{r}<\frac{2\beta}{d},
\)
then the corresponding solution $u(t)$ satisfies
\(
t^{\frac{d}{2\beta}\left(\frac{1}{w}-\frac{1}{r}\right)}
u(t)\in L^\infty\bigl((0,\infty);
L^{(r,\infty)}(\mathbb{R}^d)\bigr).
\)
\item[(d)] \textbf{Uniqueness.}
For every $q$ with $p<q<\infty$, there is at most one mild solution of \eqref{MSS:3:(4)} with a given initial datum in the class
\(
L^\infty\bigl((0,\infty);
L^{(p,\infty)}(\mathbb{R}^{d})
\cap L^{(q,\infty)}(\mathbb{R}^{d})\bigr).
\)
\end{enumerate}
\end{theorem}
%%%%%%%%%%%%%%%%%%%%%%%%%%%%%%%%%%%%%%%%%%%%%%%%%%%%%%%%%%%%
\begin{remark}\label{rem:coincide}
Under the hypotheses of Theorem \ref{mar:cskh}, and for $\|u_0\|_{(p,\infty)}$ sufficiently small, the solution given by Theorem \ref{mar:cskh}(a) coincides with the one given by Theorem \ref{thm:fullrange}; in particular, it satisfies the exponential decay estimate \eqref{eq:expdecay} and, for nonzero nonnegative data, the optimal lower bound in Theorem \ref{thm:fullrange}(iii). Indeed, by the proof of Theorem \ref{thm:fullrange}, the latter solution satisfies $\|u\|_X\leq C\|u_0\|_{(p,\infty)}\leq2\varepsilon$ for small data, so the uniqueness assertion of Theorem \ref{mar:cskh} applies.
\end{remark}
An important step in the proof of Theorem \ref{mar:cskh} is the
use of an inequality of Yamazaki type \cite{YM.2000}.
More precisely, for $1<p<q<\infty$, there exists a constant
$C>0$ such that
\begin{equation}
\int_0^\infty
t^{\frac{d}{2}\left(\frac{1}{p}-\frac{1}{q}\right)-1}
\|G(t)\psi\|_{(q,1)}\,dt
\leq C\|\psi\|_{(p,1)},
\end{equation}
for every $\psi\in L^{(p,1)}(\mathbb{R}^d)$, where $G(t)=e^{t\Delta}$
denotes the heat semigroup. A corresponding extension was obtained by Ferreira and Villamizar-Roa
in \cite{FVR} for the semigroup generated by the fractional
Laplacian, and subsequently by Kogoj, Lima, and Viana in
\cite{Kogoj2026} for the semigroup associated with the
Grushin operator. In this direction, we establish an analogous inequality for the semigroup generated by the fractional Hermite operator; see Lemma \ref{Marcin:LemCha} below. Moreover, the regularity analysis
relies on interpolation techniques and the smoothness
properties of the associated kernel.

To state our next main result, we introduce the following terminology.

Let $\mathcal{A}$ be a subset of
$\mathcal{O}(d)$, where
$\mathcal{O}(d)$ denotes the group of
orthogonal matrices of order $d$.
A function $\phi$ is said to be invariant under the action
of $\mathcal{A}$ if
\[
\phi(Tz)=\phi(z),\qquad
\text{for each }T\in\mathcal A\text{ and almost every }z\in\mathbb R^d.
\]
\begin{theorem}\label{Mar:ossr}
Assume that the hypotheses of Theorem \ref{mar:cskh}(a) hold, and let $u$ be the mild solution given there.
Then
\begin{enumerate}
    \item[(a)] If $u_0$ is nonnegative, then the solution $u$ is
    nonnegative.
    
    \item[(b)] If $u_0$ is invariant under the action of
    $\mathcal{A}$, then so is $u(t)$ for every $t>0$.
\end{enumerate}
\end{theorem}
The rest of the paper is organized as follows. Section
\ref{Mar:bmtnmfg} is devoted to preliminary material, where we
recall the basic definitions and properties of Lorentz and
Marcinkiewicz spaces in Subsection \ref{Mar:YAH}, followed by
a review of the fractional Hermite operator in Subsection
\ref{Mar:rcp}. In Section \ref{Mar:BfiRK}, we establish several
auxiliary lemmas that will be used in the proofs of our main
results. Finally, Section \ref{Marcin:RRHHH} is devoted to the
proofs of the main results stated above.
\section{Preliminaries}\label{Mar:bmtnmfg}
In this section, we introduce the notation and recall several
definitions and fundamental properties that will be used in
our analysis. We begin with the Lorentz spaces $L^{(p,q)}$
and the Marcinkiewicz spaces $L^{(p,\infty)}$, discussing
their scaling properties, embeddings, and
interpolation theory. We also recall the Hölder inequality
in these spaces. Subsequently, we introduce the fractional
Hermite operator and the associated semigroup
$S_{\mathcal{H}}^\beta(t)$, together with its Mehler kernel
representation and the Bochner subordination formula.
Throughout this paper, the symbol $C$ denotes a constant, which may take different values at different occurrences.
\subsection{Lorentz spaces}
\label{Mar:YAH}
The Lorentz spaces \(L^{(p,q)}\) and the Marcinkiewicz spaces \(L^{(p,\infty)}\) are defined as in \cite{bergh,FVR}. We denote the corresponding norms of these spaces by \(\|\cdot\|_{(p,q)}\). For completeness, we recall below the main properties of these spaces.

Let \(f:\mathbb{R}^d\to\mathbb{R}\) be a measurable function. Its rearrangement function \(f^*\) is defined  by
\[
f^*(t)=\inf\left\{c>0:
m\left(\left\{x\in\mathbb{R}^d:|f(x)|>c\right\}\right)\leq t
\right\}, \quad  t>0,
\]
where \(m\) denotes Lebesgue measure on \(\mathbb{R}^d\). The corresponding averaging function \(f^{**}\) is given by
\[
f^{**}(t)=\frac{1}{t}\int_0^t f^*(c)\,dc,
\qquad t>0.
\]
Let \(0<p<\infty\) and \(0<q\leq\infty\), or \(p=q=\infty\). The Lorentz space \(L^{(p,q)}(\mathbb{R}^d)\) consists of all measurable functions \(f:\mathbb{R}^d\to\mathbb{R}\) for which \(\|f\|_{(p,q)}^*<\infty\), where
\[
\|f\|_{(p,q)}^*
=
\begin{cases}
\displaystyle
\left[
\frac{q}{p}\int_0^\infty
\bigl(t^{1/p}f^*(t)\bigr)^q\,\frac{dt}{t}
\right]^{1/q},
& 0<p<\infty,\quad 0<q<\infty,\\[1.2em]
\displaystyle
\sup_{t>0}t^{1/p}f^*(t),
& 0<p\leq\infty,\quad q=\infty.
\end{cases}
\]
The functional \(\|\cdot\|_{(p,q)}^*\) need not satisfy the triangle inequality. A natural
way of metrizing the Lorentz space is to introduce a norm using the average function \(f^{**}\). For \(1<p<\infty\) and \(1\leq q\leq\infty\), or \(p=q=\infty\), this norm is defined by
\[
\|f\|_{(p,q)}
=
\begin{cases}
\displaystyle
\left[
\frac{q}{p}\int_0^\infty
\bigl(t^{1/p}f^{**}(t)\bigr)^q\,\frac{dt}{t}
\right]^{1/q},
& 1<p<\infty,\quad 1\leq q<\infty,\\[1.2em]
\displaystyle
\sup_{t>0}t^{1/p}f^{**}(t),
& 1<p\leq\infty,\quad q=\infty.
\end{cases}
\]

The Lorentz space \(L^{(p,q)}\), equipped with the norm \(\|\cdot\|_{(p,q)}\), is a Banach space. Moreover, the following norm equivalence holds for $1<p<\infty$ (for $p=q=\infty$ both expressions equal the essential supremum):
\begin{equation}\label{h}
\|f\|_{(p,q)}^*
\leq \|f\|_{(p,q)}
\leq \frac{p}{p-1}\|f\|_{(p,q)}^*.
\end{equation}
Lorentz spaces obey the same scaling law as the Lebesgue spaces \(L^p\). More precisely, for every \(\lambda>0\),
\[
\|f(\lambda\,\cdot)\|_{(p,q)}
=\lambda^{-d/p}\|f\|_{(p,q)},
\]
where \(1<p<\infty\) and \(1\leq q\leq\infty\).
We recall that \(L^{(p,p)}(\mathbb{R}^d)=L^p(\mathbb{R}^d)\). Moreover, for fixed \(p\), the Lorentz spaces satisfy the continuous injection
\[
L^{(p,q_1)}(\mathbb{R}^d)
\subset L^{(p,q_2)}(\mathbb{R}^d),
\qquad q_1\leq q_2.
\]
The interpolation theory for Lorentz spaces is discussed in \cite{C.B.R.S.1988}. We recall here the following standard real interpolation:
\begin{eqnarray}
\label{Mar:kdmj}
L^{(p,q)}(\mathbb{R}^d)
=
\bigl(L^1(\mathbb{R}^d),L^\infty(\mathbb{R}^d)\bigr)_{1-\frac{1}{p},q},
\qquad 1<p<\infty.
\end{eqnarray}
In addition, the real interpolation method yields the following interpolation identity for Lorentz spaces; see \cite{bergh}:
\[
\bigl(L^{(p_0,q_0)}(\mathbb{R}^d),
L^{(p_1,q_1)}(\mathbb{R}^d)\bigr)_{\theta,q}
=
L^{(p,q)}(\mathbb{R}^d),
\]
where \(0<p_0<p_1<\infty\), \(0<\theta<1\),
\(
\frac{1}{p}
=
\frac{1-\theta}{p_0}
+
\frac{\theta}{p_1},\,\,
1\leq q_0,q_1,q\leq\infty.
\)

The space \(L^{(p,\infty)}(\mathbb{R}^d)\) is commonly referred to as the Marcinkiewicz space or weak-\(L^p\) space. The duality theory of Lorentz spaces extends the classical duality results for Lebesgue spaces; see \cite{Hunt.1966}. In particular, for \(1<p<\infty\) and \(1<q<\infty\), we have
\(
\bigl(L^{(p,q)}(\mathbb{R}^d)\bigr)^*
= L^{(p',q')}(\mathbb{R}^d),
\)
where \(p'\) and \(q'\) are the conjugate exponents, defined by
\[
\frac{1}{p}+\frac{1}{p'}=1,
\qquad
\frac{1}{q}+\frac{1}{q'}=1.
\]
Moreover, \(L^{(p,\infty)}\) is the dual space of \(L^{(p',1)}\) and \(L^{(p,1)}(\mathbb{R}^d)\) is not the dual space of \(L^{(p',\infty)}(\mathbb{R}^d)\).

The following remark follows directly from the equivalence of the norm and the semi-norm in Lorentz spaces.
\begin{remark}\label{ob}
Let $1<p<\infty$ and $0<q<\infty$ with $pq>1$. If
$f\in L^{(pq,\infty)}(\mathbb{R}^d)$, then
\begin{eqnarray}
\label{Mar:rmtr}
\big\||f|^q\big\|_{(p,\infty)}
\leq \frac{p}{p-1}\|f\|_{(pq,\infty)}^q.
\end{eqnarray}
\end{remark}
We also require the following Hölder-type inequality.
\begin{proposition}[Generalized Hölder inequality \cite{Hunt.1966}]\label{Mar:tkk}
\begin{enumerate}
\item[(i)] Let $1<p_1,p_2<\infty$ satisfy
\(
\frac{1}{p_1}+\frac{1}{p_2}<1,
\)
and define $r>1$ by
\(
\frac{1}{r}=\frac{1}{p_1}+\frac{1}{p_2}.
\)
Let $1\leq s_1,s_2,s_3\leq\infty$ satisfy
\(
\frac{1}{s_1}+\frac{1}{s_2}\geq \frac{1}{s_3}.
\)
If $f\in L^{(p_1,s_1)}(\mathbb{R}^d)$ and
$g\in L^{(p_2,s_2)}(\mathbb{R}^d)$, then $h=fg\in L^{(r,s_3)}(\mathbb{R}^d)$ and
\[
\|h\|_{(r,s_3)}
\leq C\|f\|_{(p_1,s_1)}
\|g\|_{(p_2,s_2)},
\]
where $C$ depends only on $p_1,p_2,s_1,s_2,s_3$.
\item[(ii)] Let $1<p<\infty$ and $1\leq s_1,s_2\leq\infty$ with
\(
\frac{1}{s_1}+\frac{1}{s_2}\geq 1.
\)
If $f\in L^{(p,s_1)}(\mathbb{R}^d)$ and $g\in L^{(p',s_2)}(\mathbb{R}^d)$, then $fg\in L^1(\mathbb{R}^d)$ and
\[
\|fg\|_{1}
\leq C\|f\|_{(p,s_1)}\|g\|_{(p',s_2)},
\]
where \(p'\) is the conjugate exponent of \(p\). In particular, this holds for $(s_1,s_2)=(\infty,1)$.
\end{enumerate}
\end{proposition}
%%%%%%%%%%%%%%%%%%%%%%%%%%%%%%%%%%%%%
\subsection{The Fractional Hermite Operator}
\label{Mar:rcp}
The Hermite operator
\(
\mathcal{H}=-\Delta+|x|^2
\)
is essentially self-adjoint on \(C_0^\infty(\mathbb{R}^d)\), with spectrum consisting of the discrete eigenvalues
\(
\{2k+d:k\in\mathbb{N}\cup\{0\}\}.
\)
Moreover, the lowest eigenvalue \(d\) is simple, with the corresponding eigenfunction given by
\(
h_0(x)=e^{-|x|^2/2}
\)
see \cite[Chapter 1]{ST1993}. In particular, we have
\begin{equation}\label{eq:gap}
\inf\operatorname{spec}\mathcal{H}=d,
\qquad
\inf\operatorname{spec}\mathcal{H}^{\beta}=\lambda_\beta:=d^{\beta}.
\end{equation}
The semigroup $S_{\mathcal{H}}^1(t)=e^{-t\mathcal H}$ has the following Mehler kernel \cite[Chapter 1]{ST1993}:
\begin{equation}\label{Mar:gmhlsw}
K_t(x,y)=\Bigl(2\pi\sinh(2 t)\Bigr)^{-d/2}
\exp\Bigl(-\frac{1}{4}\Bigl[|x+y|^2\tanh(t)
+|x-y|^2\coth(t)\Bigr]\Bigr).
\end{equation}
Using the standard identities for hyperbolic functions,
\[
\tanh z+\coth z=2\coth(2z),
\qquad
\coth z-\tanh z=\frac{2}{\sinh(2z)},
\]
the expression in \eqref{Mar:gmhlsw} can be recast in the form
\[
K_t(x,y) =
\left(\frac{1}{2\pi\sinh(2 t)}\right)^{d/2}
\exp\left\{-\frac{1}{2}
\left[
(|x|^2+|y|^2)\coth(2t)
-\frac{2x\cdot y}{\sinh(2 t)}
\right]\right\}.
\]
For a general treatment of heat kernel methods, we refer to \cite{Davies,Ouhabaz}. The Mehler kernel corresponding to the fractional oscillator has also been studied in \cite{DGB.2023}. The kernel possesses several important properties: it is smooth, strictly positive, and symmetric, satisfying $K_t(x,y)=K_t(y,x)$. Furthermore, it obeys the Chapman--Kolmogorov identity
\[
\int K_t(x,z) K_s(z,y)\,dz=K_{t+s}(x,y).
\]
For $0<\beta<1$, we make use of Bochner's subordination \cite{Bochner1949}, \cite[Chapter IX.11]{Yosida}, \cite{SSV}. Let $\eta^\beta_t$ be the density of the $\beta$-stable subordinator at time $t$, characterized as the unique family of nonnegative functions on $(0,\infty)$ satisfying
\begin{equation}\label{p1}
\int_0^{\infty}e^{-\sigma s}\,\eta^\beta_t(s) ds=e^{-t\sigma^{\beta}},
\qquad \sigma\ge 0,\ t>0 ;
\end{equation}
consequently, $\int_0^\infty \eta^\beta_t(s) ds=1$, and the family satisfies the convolution property
\(
\eta^\beta_t*\eta^\beta_\tau=\eta^\beta_{t+\tau},
\)
where the convolution is taken on $(0,\infty)$. Moreover, the density obeys the scaling relation
\begin{equation}\label{eq:scaling-eta}
\eta^\beta_t(s)=t^{-1/\beta}\,\eta^\beta_1\bigl(t^{-1/\beta}s\bigr),
\qquad s,t>0.
\end{equation}
Using the spectral theorem together with \eqref{p1}, we obtain, for $\varphi\in L^2$,
\begin{equation}\label{E7.4}
S_{\mathcal{H}}^\beta(t)\varphi=e^{-t\mathcal{H}^{\beta}}\varphi
=\int_0^{\infty}e^{-s\mathcal{H}}\varphi\,\eta^\beta_t(s)ds .
\end{equation}
As a consequence, $S_{\mathcal{H}}^\beta(t)$ can be represented as an integral operator with a nonnegative symmetric kernel given by
\begin{equation}\label{Mar:kmkmrmmm}
K_t^\beta(x,y)=\int_0^{\infty}K_s(x,y)\,\eta^\beta_t(s) ds .
\end{equation}
For $\beta=1$, we define $K^1_t:=K_t$, adopting the convention that $\eta^1_t$ is the Dirac mass concentrated at $s=t$. Under this convention, the representations \eqref{E7.4} and \eqref{Mar:kmkmrmmm} hold.

The kernels $K^\beta_t$ also satisfy the Chapman--Kolmogorov identity, which follows from the corresponding property of $K_t$ and the convolution relation $\eta^\beta_t*\eta^\beta_\tau=\eta^\beta_{t+\tau}$. Given a measurable function $\varphi$ satisfying
\[
\int K^\beta_t(x,y)|\varphi(y)| dy<\infty
\]
for almost every $x$, we define
\begin{eqnarray}\label{Mar:dtk}
[S_{\mathcal{H}}^\beta(t)\varphi](x):=\int K^\beta_t(x,y)\varphi(y) dy.
\end{eqnarray}
In particular, for $\varphi\geq0$, this integral is well-defined with values in $[0,\infty]$. By Tonelli's theorem, the semigroup property
\(
S_{\mathcal{H}}^\beta(t)S_{\mathcal{H}}^\beta(\tau)\varphi=S_{\mathcal{H}}^\beta(t+\tau)\varphi
\)
holds for every nonnegative function $\varphi$, and also for any $\varphi$ such that $S_{\mathcal{H}}^\beta(t+\tau)|\varphi|<\infty$ almost everywhere.
%%%%%%%%%%%%%%%%%%%%%%%%%%%%%%%%%%%%%%%%%
\section{Lemmata}\label{Mar:BfiRK}
In this section, we establish several auxiliary lemmas that
play an essential role in the proofs of our main results.

We begin by presenting a Yamazaki-type lemma (see \cite{YM.2000}).
%%%%%%%%%%%%%%%%%%%%%%%%%%%%%%%%%%%%%%%%%%%%
\begin{lemma}\label{Marcin:LemCha}
 Let \(1<p<q<\infty\) and \(0<\beta\leq 1\). Then 
 \begin{equation}\label{Marcin:ratbhr}
\int_{0}^{\infty} t^{\frac{d}{2\beta}\left(\frac{1}{p}-\frac{1}{q}\right)-1} \|S_{\mathcal{H}}^\beta(t) \psi\|_{(q, 1)}\, dt \leq C\|\psi\|_{(p, 1)},
\qquad \psi\in L^{(p,1)}(\mathbb R^d).
\end{equation}
\end{lemma}
\begin{proof}
Set $\gamma:=\frac{d}{2\beta}\left(\frac{1}{p}-\frac{1}{q}\right)-1$ and $E:=L^{(q,1)}(\mathbb R^d)$, and consider the linear operator
\begin{eqnarray}
\label{Marcin:motorla}
(T\psi)(t):=
t^{\gamma}\,S_{\mathcal{H}}^\beta(t)\psi,
\qquad t>0,
\end{eqnarray}
which maps functions on $\mathbb R^d$ to $E$-valued functions on $(0,\infty)$; the left-hand side of \eqref{Marcin:ratbhr} equals $\|T\psi\|_{L^1((0,\infty);E)}$.
Choose $1<p_1<p<p_2<q$ and $\theta\in(0,1)$ such that
\[
\frac{1}{p}=\frac{1-\theta}{p_1}+\frac{\theta}{p_2}
\qquad\text{and}\qquad
\frac{1}{p}-\frac{1}{p_2}< \frac{2\beta}{d}.
\]
By \eqref{Marcin:metaphr}, we have
\[
\big\|S_{\mathcal{H}}^\beta(t)\psi\big\|_{(q,1)}
\leq C\,t^{-\frac{d}{2\beta}\left(\frac{1}{p_j}-\frac{1}{q}\right)}
\|\psi\|_{(p_j,1)},
\qquad
\psi\in L^{(p_j,1)}(\mathbb{R}^d),\quad j=1,2.
\]
Set
\(
\frac{1}{w_j}
=\frac{d}{2\beta}\left(\frac{1}{p_j}-\frac{1}{p}\right)+1,
\)
so that \(0<w_1<1<w_2<\infty\) (the last inequality uses $\frac1p-\frac1{p_2}<\frac{2\beta}{d}$). Substituting the above estimate into \eqref{Marcin:motorla}, we obtain
\begin{equation*}
\|(T\psi)(t)\|_{E}\leq C\,t^{-1/w_j}\|\psi\|_{(p_j,1)},\qquad t>0.
\end{equation*}
Since the function $t\mapsto t^{-1/w_j}$ has distribution function $c\mapsto c^{-w_j}$ on $(0,\infty)$, it belongs to $L^{(w_j,\infty)}(0,\infty)$ with quasi-norm $\|t^{-1/w_j}\|^*_{(w_j,\infty)}=1$. Hence
\[
T:L^{(p_j,1)}(\mathbb R^d)\longrightarrow L^{(w_j,\infty)}\big((0,\infty);E\big)
\quad\text{boundedly},\qquad j=1,2,
\]
where $L^{(w,\infty)}((0,\infty);E)$ denotes the ($E$-valued) Lorentz space of strongly measurable $F$ with $\|F(\cdot)\|_E\in L^{(w,\infty)}(0,\infty)$; for $w_1<1$ this is only a quasi-Banach space, which is admissible in the real method \cite[Chapter 3]{bergh}.
%%%%%%%%%%%%%%%%%%%%%%%%%%%%%%%%%%%%%%%%%%%%

Observe that
\[
\frac{1-\theta}{w_1}+\frac{\theta}{w_2}
=\frac{d}{2\beta}\left(\frac{1-\theta}{p_1}+\frac{\theta}{p_2}-\frac1p\right)+1=1,
\]
and that the following real interpolation identities hold \cite[Sections 5.3 and 5.6]{bergh}, \cite{YM.2000}:
\[
L^{(p,1)}(\mathbb R^d)=\big(L^{(p_1,1)}(\mathbb R^d),L^{(p_2,1)}(\mathbb R^d)\big)_{\theta,1}
\]
and
\[
L^{(1,1)}\big((0,\infty);E\big)=L^{1}\big((0,\infty);E\big)=\big(L^{(w_1,\infty)}((0,\infty);E),L^{(w_2,\infty)}((0,\infty);E)\big)_{\theta,1}.
\]
Since $T$ is linear, the interpolation theorem for the real method yields
\[
T:L^{(p,1)}(\mathbb R^d)\longrightarrow
L^{1}\big((0,\infty);E\big),
\qquad
\int_0^\infty\|(T\psi)(t)\|_{(q,1)}\,dt
\leq C\|\psi\|_{(p,1)}.
\]
This establishes \eqref{Marcin:ratbhr}.
\end{proof}
Let $f(v)=|v|^{m-1}v$, $v\in\mathbb{R}$. For $g:(0,\infty)\to L^{(p,\infty)}(\mathbb R^d)$, define the (nonlinear) operator
\[
\xi(g)=\int_0^\infty
S_{\mathcal{H}}^\beta(s)\,f\big(g(s)\big)\,\mathrm{d}s,
\]
where the integral is understood in the weak-$*$ sense in $L^{(p,\infty)}=\big(L^{(p',1)}\big)^*$, that is, $\langle \xi(g),\psi\rangle=\int_0^\infty\langle f(g(s)),S_{\mathcal{H}}^\beta(s)\psi\rangle\,\mathrm{d}s$ for $\psi\in L^{(p',1)}$; the estimates below show that this integral converges absolutely.
The boundedness of this operator is established in the following lemma.
\begin{lemma}\label{Mar:Mobchg}
For \(
d>2\beta
\), \(
p=\frac{d}{2\beta}(m-1)
\). Let
\(
g\in L^\infty\big((0,\infty);L^{(p,\infty)}\big)\)
and
\(
\frac{d}{d-2\beta}<m<\infty.
\)
Then
\begin{equation}\label{Mar:ktkmsch}
\|\xi(g)\|_{(p,\infty)}
\leq C\sup_{t>0}\|g(t)\|_{(p,\infty)}^m.
\end{equation}
Furthermore, if
\(
g\in L^\infty\big((0,\infty);
L^{(p,\infty)}\cap L^{(q,\infty)}\big)\)
with
\(
\frac{d}{d-2\beta}<q<\infty,
\)
then
\begin{equation}\label{nonl2}
\|\xi(g)\|_{(q,\infty)}
\leq C
\left(\sup_{t>0}\|g(t)\|_{(p,\infty)}\right)^{m-1}
\sup_{t>0}\|g(t)\|_{(q,\infty)}.
\end{equation}
\end{lemma}
%%%%%%%%%%%%%%%%%%%%%%%%%%%%%%%%%%%%%%%%%%%%
\begin{proof}
Let $\psi\in L^{(p',1)}(\mathbb{R}^{d})$. Using the duality $L^{(p,\infty)}=(L^{(p',1)})^*$ (with equivalent norms), equation \eqref{HO:THAK}, the generalized Hölder
inequality in Proposition \ref{Mar:tkk} and Remark \ref{ob}, we obtain
\begin{align*}
\|\xi(g)\|_{(p,\infty)}
&\leq C\sup_{\|\psi\|_{(p',1)}=1}
\left|\int_{\mathbb{R}^{d}}\xi(g)(z)\psi(z)\,\mathrm{d}z\right| \\
&=C\sup_{\|\psi\|_{(p',1)}=1}
\left|\int_0^\infty\int_{\mathbb{R}^{d}}
\big(S_{\mathcal{H}}^\beta(s)f(g)\big)(z)\psi(z)
\,\mathrm{d}z\,\mathrm{d}s\right| \\
&=C\sup_{\|\psi\|_{(p',1)}=1}
\left|\int_0^\infty\int_{\mathbb{R}^{d}}
f(g(s))\,(S_{\mathcal{H}}^\beta(s)\psi)
\,\mathrm{d}z\,\mathrm{d}s\right|  \\
&\leq
C\sup_{\|\psi\|_{(p',1)}=1}
\int_0^\infty
\|f(g(s))\|_{\left(\frac{p}{m},\infty\right)}
\|S_{\mathcal{H}}^\beta(s)\psi\|_{\left(\frac{p}{p-m},1\right)}
\,\mathrm{d}s \\
&\leq C\,\sup_{t>0}\|g(t)\|_{(p,\infty)}^m
\sup_{\|\psi\|_{(p',1)}=1}
\int_0^\infty
\|S_{\mathcal{H}}^\beta(s)\psi\|_{\left(\frac{p}{p-m},1\right)}
\,\mathrm{d}s.
\end{align*}
Since
\[
\frac{p}{p-m}>p'=\frac{p}{p-1}
\]
and
\[
\frac{d}{2\beta}
\left(\frac{1}{p'}-\frac{p-m}{p}\right)-1=0,
\]
Lemma \ref{Marcin:LemCha} yields equation \eqref{Mar:ktkmsch}.

To prove \eqref{nonl2}, we follow the same argument. Let \(r>1\) be such that
\[
\frac{1}{r}=\frac{m-1}{p}+\frac{1}{q}.
\]
Using duality, equation \eqref{Mar:rmtr} and the Hölder inequality, we have
\begin{eqnarray}\label{Mar:llghs}
\|\xi(g)\|_{(q,\infty)}
\leq
C\sup_{\|\psi\|_{(q',1)}=1}
\int_0^\infty
\|f(g(s))\|_{(r,\infty)}\,
\|S_{\mathcal H}^\beta(s)\psi\|_{(r',1)}
\,\mathrm{d}s
\end{eqnarray}
and 
\begin{eqnarray}\label{Mar:docsak}
\|f(g(s))\|_{(r,\infty)}
\leq
C\|g(s)\|_{(p,\infty)}^{m-1}
\,\|g(s)\|_{(q,\infty)}.
\end{eqnarray}
Substituting \eqref{Mar:docsak} in \eqref{Mar:llghs}, we obtain
\begin{eqnarray*}
\|\xi(g)\|_{(q,\infty)}
\leq
C\sup_{t>0}\|g(t)\|_{(p,\infty)}^{m-1}
\,\sup_{t>0}\|g(t)\|_{(q,\infty)}\sup_{\|\psi\|_{(q',1)}=1}
\int_0^\infty \|S_{\mathcal H}^\beta(s)\psi\|_{(r',1)}
\,\mathrm{d}s.
\end{eqnarray*}
Furthermore, since \(q'<r'\) and
\[
\frac{d}{2\beta}
\left(\frac{1}{q'}-\frac{1}{r'}\right)
=
\frac{d}{2\beta}
\left(\frac{1}{r}-\frac{1}{q}\right)
=
\frac{d}{2\beta}\,\frac{m-1}{p}
=1,
\]
applying the Yamazaki-type inequality in Lemma \ref{Marcin:LemCha}
with \((p,q)=(q',r')\), we obtain the desired equation
\eqref{nonl2}. This completes the proof.
\end{proof}
%%%%%%%%%%%%%%%%%%%%%%%%%%%%%%%%%%%%%%%%%%%%
Now, we recall the following contraction principle, which is based on
\cite[Lemma 3.9]{FVR}. This result will be useful in controlling
the constants arising in subsequent arguments.

\begin{lemma}\label{Mar:dnjk}
Let $1<m<\infty$, let $X$ be a Banach space equipped with
the norm $\|\cdot\|$, and let $B:X\to X$ satisfy
\begin{eqnarray}\label{Mar:mjyns}
\|B(x)\|\leq C\,\|x\|^m
\end{eqnarray}
and
\begin{eqnarray}\label{Mar:acuhgmk}
\|B(x)-B(z)\|
\leq C\|x-z\|\,
\big(\|x\|^{m-1}+\|z\|^{m-1}\big).
\end{eqnarray}
Let $R>0$ denote the unique positive solution of
\(
2^m C a^{m-1}=1.
\)
For any $0<\varepsilon<R$ and $y\in X$ with
$\|y\|<\varepsilon$, there exists a solution $x\in X$ of
\(
x=y+B(x)
\)
such that $\|x\|\leq 2\varepsilon$. Moreover, the solution is unique in the ball centred at the
origin with radius $2\varepsilon$, denoted by
\(
B_{2\varepsilon}=\overline{B}(0,2\varepsilon).
\)
In addition, the solution depends continuously on $y$ in the
following sense: if $\|\widetilde y\|\leq\varepsilon$ and
$\widetilde x=\widetilde y+B(\widetilde x)$ with
$\|\widetilde x\|\leq 2\varepsilon$, then
\[
\|x-\widetilde x\|
\leq
\frac{1}{1-2^m C\varepsilon^{m-1}}
\|y-\widetilde y\|.
\]
\end{lemma}
%%%%%%%%%%%%%%%%%%%%%%%%%%%%%%%%%%%%%%%%%%%%
The following Lipschitz estimate, obtained by combining
the pointwise inequality $|f(a)-f(b)|\leq m|a-b|\,(|a|^{m-1}+|b|^{m-1})$, $a,b\in\mathbb R$,
with Proposition \ref{Mar:tkk} and Remark \ref{ob}, is worth noting.
\begin{lemma}\label{lem:Lipschitz}
Let $f:\mathbb{R}\to\mathbb{R}$ be given by
$f(w)=|w|^{m-1}w$, where $1<m<r<\infty$. Then there exists $C=C(m,r)>0$ such that, for all $u,v\in L^{(r,\infty)}(\mathbb R^d)$,
\begin{equation}\label{desif}
\|f(u)-f(v)\|_{\left(\frac{r}{m},\infty\right)}
\leq
C\|u-v\|_{(r,\infty)}
\left[
\|u\|_{(r,\infty)}^{m-1}
+\|v\|_{(r,\infty)}^{m-1}
\right].
\end{equation}
\end{lemma}
%%%%%%%%%%%%%%%%%%%%%%%%%%%%%%%%%%%%%%%%%%%
We conclude this section by establishing a lemma that will
play an important role in the proof of the regularity assertion
in Theorem \ref{mar:cskh}.
\begin{lemma}\label{Mar:PnaLCgh}
Under the hypotheses of Theorem \ref{mar:cskh}(c), we have
 \begin{eqnarray} \label{Mar:mobsjb}
&&\sup_{t>0} t^{\frac{d}{2\beta}\left(\frac{1}{w}-\frac{1}{r}\right)}\|E(u)(t)\|_{(r,\infty)}
\nonumber \\ &\leq& 
C \sup_{t>0}\|u(t)\|_{(w,\infty)}
\left(\sup_{t>0}t^{\frac{\alpha}{2}}
\|u(t)\|_{(q,\infty)}\right)^{m-1}.
\end{eqnarray}
\end{lemma}
\begin{proof}
Let $a>1$ be defined by
\(
\frac{1}{a}=\frac{1}{w}+\frac{m-1}{q}.
\)
By Hölder's inequality, we obtain
\[
\begin{aligned}
\|f(u)\|_{(a,\infty)}
&\leq C\|u\|_{(w,\infty)}
\|u\|_{(q,\infty)}^{m-1}.
\end{aligned}
\]
Furthermore, the condition
\(
\frac{1}{w}+\frac{m-1}{q}-\frac{1}{r}
<\frac{2\beta}{d}
\)
ensures that
\(
\frac{d}{2\beta}\left(\frac{1}{a}-\frac{1}{r}\right)<1.
\)
Consequently, we obtain the following estimate
\begin{eqnarray*}
\|E(u)(t)\|_{(r,\infty)}
 &\leq& C\int_0^t (t-s)^{-\frac{d}{2\beta}
\left(\frac{1}{a}-\frac{1}{r}\right)}
\|u\|_{(w,\infty)}\,\|u\|_{(q,\infty)}^{m-1}\,ds.
\end{eqnarray*}
Set
\(
M_w=\sup_{t>0}
\|u(t)\|_{(w,\infty)}
\) and 
\(
M_q=\sup_{t>0}
t^{\alpha/2}\,\|u(t)\|_{(q,\infty)}
\).
Then, for every $s>0$,
\(
\|u(s)\|_{(w,\infty)} \leq M_w
\)
and
\(
\|u(s)\|_{(q,\infty)}^{m-1}
\leq M_q^{m-1} s^{-\frac{\alpha(m-1)}{2}}.
\)
Thus, we have
\begin{eqnarray*}
\|E(u)(t)\|_{(r,\infty)}
&\leq& C M_w\,M_q^{m-1} \int_0^t (t-s)^{-\frac{d}{2\beta}
\left(\frac{1}{a}-\frac{1}{r}\right)}
s^{-\frac{\alpha}{2}(m-1)}\,ds
\\
&\leq& C\,M_w\,M_q^{m-1}\,t^{-\frac{d}{2\beta}
\left(\frac{1}{a}-\frac{1}{r}\right)
-\frac{\alpha}{2}(m-1)+1}
\\
&=&C\,M_w\,M_q^{m-1}\,t^{-\frac{d}{2\beta}
\left(\frac{1}{w}-\frac{1}{r}\right)}.
\end{eqnarray*}
\end{proof}

\begin{lemma}\label{lem:explorentz}
Let $1\leq r\leq\infty$ and $\lambda_\beta=d^\beta$.
\begin{enumerate}
\item[(i)] For $1<a<\infty$, there exists $C>0$ such that $\|S_{\mathcal H}^\beta(t)\varphi\|_{(a,r)}\leq Ce^{-\lambda_\beta t}\|\varphi\|_{(a,r)}$ for all $t>0$.
\item[(ii)] For $1<a\leq b<\infty$, there exists $C>0$ such that $\|S_{\mathcal H}^\beta(t)\varphi\|_{(b,r)}\leq Ce^{-\lambda_\beta t}\|\varphi\|_{(a,r)}$ for all $t\geq1$.
\end{enumerate}
\end{lemma}
\begin{proof}
Integrating the Mehler kernel in $y$ gives $(\cosh 2v)^{-d/2}\exp[-\tfrac12\tanh(2v)|x|^2]$. By symmetry the same bound holds for the column integrals. Thus interpolation of the $L^1$ and $L^\infty$ bounds gives $\|e^{-v\mathcal H}\|_{L^s\to L^s}\leq\min\{1,2^{d/2}e^{-dv}\}$ for $1\leq s\leq\infty$. Subordination and \eqref{p1} give $\|S_{\mathcal H}^\beta(t)\|_{L^s\to L^s}\leq\min\{1,2^{d/2}e^{-\lambda_\beta t}\}$. For $t\geq1$ and $1<s\leq\sigma<\infty$, apply \eqref{Marcin:FHO:BPMJH} at time $1/2$ and the diagonal bound at time $t-1/2$ to obtain $\|S_{\mathcal H}^\beta(t)\|_{L^s\to L^\sigma}\leq Ce^{-\lambda_\beta t}$. Part (i) follows by real interpolation between $L^{a_0}$ and $L^{a_1}$ with $1<a_0<a<a_1<\infty$, and part (ii) follows exactly as in the proof of Theorem \ref{HO:TTBa}, by interpolating the bounds $L^{a_j}\to L^{b_j}$, $j=0,1$. In both cases the interpolated operator norm is bounded by $C$ times the common factor $e^{-\lambda_\beta t}$.
\end{proof}

\section{Proof of Main Results}
\label{Marcin:RRHHH}
In this section, we provide the detailed proofs of the main results stated in Section \ref{Mar:tdmlgfd}. We make use of the preliminary and auxiliary lemmas established in Section \ref{Mar:BfiRK}.

We begin with the linear estimates on Lorentz spaces.
\begin{proof}[Proof of Theorem \ref{HO:TTBa}]
Fix $1<p\leq q<\infty$ and $1\leq r\leq\infty$, and set $\delta:=\frac1p-\frac1q\in[0,1)$. Choose $1<p_0<p<p_1<\infty$ with $\frac{1}{p_1}>\delta$ (possible since $\frac1p-\delta=\frac1q>0$), and define $q_0,q_1$ by
\[
\frac{1}{q_j}=\frac{1}{p_j}-\delta,\qquad j=0,1,
\]
so that $1<p_j\leq q_j<\infty$ and $q_0\neq q_1$. Let $\theta\in(0,1)$ be such that $\frac{1}{p}=\frac{1-\theta}{p_0}+\frac{\theta}{p_1}$; then automatically $\frac{1}{q}=\frac{1-\theta}{q_0}+\frac{\theta}{q_1}$. By \eqref{Mar:kdmj} and the reiteration theorem \cite[Theorem 5.3.1]{bergh},
\[
L^{(p,r)}=(L^{p_0},L^{p_1})_{\theta,r},\qquad L^{(q,r)}=(L^{q_0},L^{q_1})_{\theta,r},
\]
with equivalent norms. Furthermore, estimate \eqref{Marcin:FHO:BPMJH} yields
\[
S_{\mathcal{H}}^\beta(t):L^{p_j}(\mathbb R^d)\longrightarrow L^{q_j}(\mathbb R^d),
\qquad \|S_{\mathcal{H}}^\beta(t)\|_{L^{p_j}\to L^{q_j}}\leq C\,t^{-\frac{d}{2\beta}\left(\frac{1}{p_j}-\frac{1}{q_j}\right)},\quad j=0,1.
\]
By the interpolation theorem for the real method \cite[Theorem 3.1.2]{bergh}, we obtain
\begin{eqnarray*}
\|S_{\mathcal{H}}^\beta(t)\|_{L^{(p,r)}\rightarrow L^{(q,r)}} &\leq&
C\,\|S_{\mathcal{H}}^\beta(t)\|^{1-\theta}_{L^{p_0}\rightarrow L^{q_0}}\,\|S_{\mathcal{H}}^\beta(t)\|^{\theta}_{L^{p_1}\rightarrow L^{q_1}}
\\ &\leq&
C\,t^{-\frac{d}{2\beta}\left(\frac{1}{p_0}-\frac{1}{q_0}\right)(1-\theta)}\,t^{-\frac{d}{2\beta}\left(\frac{1}{p_1}-\frac{1}{q_1}\right)\theta}
\\ &=& C\,t^{-\frac{d}{2\beta}\left(\frac{1-\theta}{p_0}+\frac{\theta}{p_1}-\left(\frac{1-\theta}{q_0}+\frac{\theta}{q_1} \right) \right)}
\\ &=& C\,t^{-\frac{d}{2\beta}\left(\frac{1}{p}-\frac{1}{q}\right)},
\end{eqnarray*}
where \(\frac{1}{p}=\frac{1-\theta}{p_0}+\frac{\theta}{p_1}\) and \(\frac{1}{q}=\frac{1-\theta}{q_0}+\frac{\theta}{q_1}\). By the estimate \eqref{Marcin:metaphr} and the  duality relation
\(\big(L^{(p',1)}\big)^*=L^{(p,\infty)}\), the pairing in
\eqref{HO:THAK} is well defined. Moreover, since $K^\beta_t\geq0$,
\[
\int_{\mathbb R^d}\int_{\mathbb R^d}K^\beta_t(x,y)|g(y)||\varphi(x)|\,dy\,dx
=\langle S_{\mathcal H}^\beta(t)|g|,|\varphi|\rangle
\leq C\|g\|_{(p,\infty)}\|\varphi\|_{(p',1)}<\infty,
\]
so Fubini's theorem may be applied in the following computation:
\begin{eqnarray*}
\langle S_{\mathcal{H}}^\beta(t)g,\varphi\rangle &=&
\int_{\mathbb{R}^d} \left( \int_{\mathbb{R}^d} K^\beta_t(x,y)g(y) dy \right ) \varphi(x) dx.
\end{eqnarray*}
Exploiting the symmetry of the kernel \(K_t^\beta\), we obtain
\begin{eqnarray*}
\langle S_{\mathcal{H}}^\beta(t)g,\varphi\rangle &=&
\int_{\mathbb{R}^d} g(y) \left( \int_{\mathbb{R}^d} K^\beta_t(y,x)\,\varphi(x) dx \right )  dy
\\ &=&
\langle g,S_{\mathcal{H}}^\beta(t)\varphi\rangle.
\end{eqnarray*}
\end{proof}
%%%%%%%%%%%%%%%%%%%%%%%%%%%%%%%%%%%%%%%%%%%%
The estimates of Proposition \ref{prop:LorentzOD}, in which the second Lorentz index may change, rest instead on a pointwise comparison of kernels.
\begin{proof}[Proof of Proposition \ref{prop:LorentzOD}]
(i) We first show that $S_{\mathcal{H}}^\beta(t)$ is pointwise dominated by the fractional heat semigroup. Since $\sinh(2s)\geq 2s$, $\tanh s\geq0$ and $\coth s\geq 1/s$ for $s>0$, the Mehler kernel satisfies
\[
K_s(x,y)\leq (4\pi s)^{-d/2}\exp\Bigl(-\frac{|x-y|^2}{4s}\Bigr)=:G_s(x-y),
\]
where $G_s$ is the Gauss--Weierstrass kernel of $e^{s\Delta}$. Integrating against $\eta^\beta_t$ and using \eqref{Mar:kmkmrmmm} together with the subordination formula for $e^{-t(-\Delta)^\beta}$, we get
\[
0\leq K_t^\beta(x,y)\leq \int_0^\infty G_s(x-y)\,\eta^\beta_t(s)\,ds=P^\beta_t(x-y),
\]
where $P_t^\beta$ is the kernel of $e^{-t(-\Delta)^\beta}$, that is, $\widehat{P_t^\beta}(\xi)=e^{-t|\xi|^{2\beta}}$. Hence, by \eqref{Mar:dtk},
\[
|S_{\mathcal{H}}^\beta(t)\varphi|\leq P^\beta_t*|\varphi|\qquad\text{a.e.}
\]
Since $|f|\leq|g|$ implies $f^{*}\leq g^{*}$ and $f^{**}\leq g^{**}$, all Lorentz norms are monotone, and therefore $\|S_{\mathcal{H}}^\beta(t)\varphi\|_{(q,s)}\leq\|P^\beta_t*|\varphi|\|_{(q,s)}$.

Define $\rho$ by $1+\frac1q=\frac1p+\frac1\rho$. Since $p<q$, we have $1<\rho<\infty$. By O'Neil's Young-type inequality for Lorentz spaces \cite{ONeil1963},
\[
\|f*g\|_{(q,s)}\leq C\|f\|_{(p,r)}\|g\|_{(\rho,\sigma)}
\qquad\text{whenever}\quad \frac1r+\frac1\sigma\geq\frac1s .
\]
Choosing $\sigma=1$, the condition $\frac1r+1\geq\frac1s$ holds for all $r,s\in[1,\infty]$. Moreover, $P_1^\beta\in L^1\cap L^\infty$: it is nonnegative with integral one, and it is bounded because $e^{-|\xi|^{2\beta}}\in L^1(\mathbb R^d)$. Hence $P_1^\beta\in(L^1,L^\infty)_{1-1/\rho,1}=L^{(\rho,1)}$. Since $P_t^\beta(x)=t^{-\frac{d}{2\beta}}P_1^\beta(t^{-\frac{1}{2\beta}}x)$, the scaling law of Lorentz norms gives
\[
\|P^\beta_t\|_{(\rho,1)}=t^{-\frac{d}{2\beta}\left(1-\frac1\rho\right)}\|P^\beta_1\|_{(\rho,1)}
=t^{-\frac{d}{2\beta}\left(\frac1p-\frac1q\right)}\|P^\beta_1\|_{(\rho,1)}.
\]
Combining these estimates yields \eqref{Marcin:OD}. The small-time power is optimal. Put $R=t^{1/(2\beta)}\leq1$ and $B=B(0,R)$. For $x,y\in B$ and $R^2\leq v\leq2R^2$, Mehler's formula gives $K_v(x,y)\geq cR^{-d}$. For $\beta<1$, \eqref{eq:scaling-eta} assigns this interval the fixed positive mass $\int_1^2\eta_1^\beta(v)\,dv$; for $\beta=1$ it contains $v=t$. Thus $S_{\mathcal H}^\beta(t)\mathbf1_B\geq c\mathbf1_B$. Since $\|\mathbf1_B\|_{(a,b)}\asymp R^{d/a}$, the operator norm is at least $cR^{d/q-d/p}$.

(ii)--(iii) Let $1<p,q<\infty$, and suppose that
\[
\|S_{\mathcal{H}}^\beta(t)\varphi\|_{(q,s)}\leq C\,t^{-\gamma}\|\varphi\|_{(p,r)}\qquad\text{for all } t>0 \text{ and all } \varphi\in L^{(p,r)},
\]
where $\gamma=\frac{d}{2\beta}\left(\frac1p-\frac1q\right)\leq0$. Fix $\varphi\in L^{(p,r)}$ and a bounded, compactly supported function $\psi$. Since $\psi\in L^{p_0}\cap L^{p_1}$, let $1<p_0<p'<p_1<\infty$. We first note that
\begin{equation}\label{Mar:strcont}
\|S_{\mathcal{H}}^\beta(t)\psi-\psi\|_{(p',r)}\longrightarrow0\qquad\text{as } t\to0^+,\,\,1\leq r \leq \infty.
\end{equation}
Indeed, $(S_{\mathcal{H}}^\beta(t))_{t\geq0}$ is a strongly continuous semigroup on $L^{s}(\mathbb R^d)$ for every $1\leq s<\infty$, being a symmetric sub-Markovian semigroup (see \cite{Davies,Ouhabaz} and \cite[Lemma 4.6]{DGB.2023}). For $\theta\in(0,1)$ with $\frac{1}{p'}=\frac{1-\theta}{p_0}+\frac{\theta}{p_1}$. Since $L^{(p',r)}=(L^{p_0},L^{p_1})_{\theta,r}$, we have the interpolation inequality $\|h\|_{(p',r)}\leq C\|h\|_{p_0}^{1-\theta}\|h\|_{p_1}^{\theta}$ \cite[Chapter 3]{bergh}, and applying it to $h=S_{\mathcal{H}}^\beta(t)\psi-\psi$ gives \eqref{Mar:strcont}. Hence, by \eqref{HO:THAK} (which extends to these pairings by the same Fubini argument) and Proposition \ref{Mar:tkk},
\begin{align*}
|\langle\varphi,\psi\rangle|
&=\lim_{t\to0^+}|\langle S_{\mathcal{H}}^\beta(t)\varphi,\psi\rangle|
\leq C\liminf_{t\to0^+}\|S_{\mathcal{H}}^\beta(t)\varphi\|_{(q,s)}\|\psi\|_{(q',s')}\\
&\leq C\Bigl(\liminf_{t\to0^+}t^{-\gamma}\Bigr)\|\varphi\|_{(p,r)}\|\psi\|_{(q',s')}.
\end{align*}
Taking the supremum over bounded, compactly supported $\psi$ with $\|\psi\|_{(q',s')}\leq1$, and using that this supremum is equivalent to $\|\varphi\|_{(q,s)}$ (Lorentz duality combined with the Fatou property of Lorentz norms \cite{C.B.R.S.1988}), we obtain
\[
\|\varphi\|_{(q,s)}\leq C\Bigl(\liminf_{t\to0^+}t^{-\gamma}\Bigr)\|\varphi\|_{(p,r)}.
\]

If $q<p$, then $-\gamma>0$ and $t^{-\gamma}\to0$, so $\varphi=0$ for every $\varphi\in L^{(p,r)}$, which is absurd; this proves (iii).
If $p=q$, then $\gamma=0$ and we obtain the continuous inclusion $L^{(p,r)}\subset L^{(p,s)}$, which holds only if $r\leq s$ \cite{C.B.R.S.1988,Hunt.1966}. Conversely, if $r\leq s$, Theorem \ref{HO:TTBa} with $q=p$ and the embedding $L^{(p,r)}\subset L^{(p,s)}$ give the estimate. This proves (ii).
\end{proof}
%%%%%%%%%%%%%%%%%%%%%%%%%%%%%%%%%%%%%%%%%%%%
We now turn to the nonlinear problem and construct the global solution by a fixed-point argument in $X$.
\begin{proof}[Proof of Theorem \ref{mar:cskh}(a)]
Recalling \eqref{Mar:mgklb}, we introduce the mapping $\mathscr{F}:X\to X$ by
\[
\mathscr{F}(u)(t)=S_{\mathcal{H}}^\beta(t)u_0+E(u)(t).
\]
For $R>0$, denote by $B_X(R)$ the closed ball in $X$ as in Lemma \ref{Mar:dnjk}, centered at the origin and of radius $R$, that is,
\(
B_X(R):=\{w\in X:\|w\|_X\leq R\}.
\)

By Theorem \ref{HO:TTBa}, there exists a constant $C'>0$ such that
\[
\|S_{\mathcal{H}}^\beta(t)u_0\|_{(p,\infty)}
\leq C'\|u_0\|_{(p,\infty)},
\qquad t>0.
\]
Choosing $\delta_p>0$ sufficiently small, we obtain
\begin{equation}\label{mar:sirra}
\|S_{\mathcal{H}}^\beta(\cdot)u_0\|_{X}
\leq \varepsilon,
\qquad t>0,
\end{equation}
where $0<\varepsilon<R$ and $R$ is the threshold of Lemma \ref{Mar:dnjk} for the common nonlinear constant $C_p$ obtained below.

Following the approach of \cite{FVR}, we define
\[
h(s,\cdot) =
\begin{cases}
u(t-s,\cdot), & 0<s<t,\\
0, & \text{otherwise}.
\end{cases}
\]
Recall from equation \eqref{Mar:mgklb} that 
\begin{eqnarray*}
E(u)(t)=\int_0^t S_{\mathcal{H}}^\beta(t-s)
|u|^{m-1}\,u(s)\,\mathrm{d}s.
\end{eqnarray*}
Introducing the change of variables \(\tau=t-s\), we have
\begin{eqnarray*}
E(u)(t)&=&\int_0^t S_{\mathcal{H}}^\beta(\tau)\,
|u|^{m-1}\,u(t-\tau)\,\mathrm{d}\tau
\\ &=& \int_0^\infty S_{\mathcal{H}}^\beta(\tau)
f(h)(\tau)\,\mathrm{d}\tau\,\,=\,\,\xi(h).
\end{eqnarray*}
Applying Lemma \ref{Mar:Mobchg}, we obtain
\begin{eqnarray} \label{Mar:chdaqi}
\|E(u)(t)\|_{(p,\infty)}
&\leq& C\sup_{t>0}\|h(t)\|_{(p,\infty)}^m
\nonumber \\&\leq&
C\,\|u\|_X^m.
\end{eqnarray}
%%%%%%%%%%%%%%%%%%%%%%%%%%%%%%%%%%%%%%%%%%%
The nonnegative kernel applied to $|f(u)|$ gives a jointly measurable time-space integral by Tonelli's theorem. At each $t$, the preceding dual estimate applied to $|u|$ bounds its pairing with every nonnegative test function; it is therefore locally integrable and finite almost everywhere in space. The signed integral consequently defines a jointly measurable representative of $E(u)$.

Similarly, for \(u,v\in B_X(R)\), using \eqref{HO:THAK} and
Proposition \ref{Mar:tkk}, we obtain
\begin{eqnarray*}
&&\|(E(u)-E(v))(t)\|_{(p,\infty)}
\\ &\leq& C\sup_{\|\psi\|_{(p',1)}=1}
\left|
\left\langle
\int_0^t S_{\mathcal{H}}^\beta(t-s)
\bigl(f(u)(s)-f(v)(s)\bigr)\,ds,
\psi
\right\rangle
\right|
\\ &\leq& C\sup_{\|\psi\|_{(p',1)}=1}
\int_0^t
\left|
\left\langle
f(u)(s)-f(v)(s),
S_{\mathcal{H}}^\beta(t-s)\psi
\right\rangle
\right|\,ds
\\ &\leq& C\sup_{\|\psi\|_{(p',1)}=1}
\int_0^t \|f(u)(s)-f(v)(s)\|_{(p/m,\infty)}\,\|S_{\mathcal{H}}^\beta(t-s)\psi\|_{(\frac{p}{p-m},1)}\,ds.
\end{eqnarray*}
Introducing the change of variables \(\tau=t-s\), we have
\begin{eqnarray*}
&&\|(E(u)-E(v))(t)\|_{(p,\infty)}
\\ &\leq& C\sup_{\|\psi\|_{(p',1)}=1}
\int_0^t \|f(u)(t-\tau)-f(v)(t-\tau)\|_{(p/m,\infty)}\,\|S_{\mathcal{H}}^\beta(\tau)\psi\|_{(\frac{p}{p-m},1)}\,d\tau
\\ &\leq& C\sup_{0<s<t} \|f(u)(s)-f(v)(s)\|_{(p/m,\infty)}\sup_{\|\psi\|_{(p',1)}=1}\int_0^t \|S_{\mathcal{H}}^\beta(\tau)\psi\|_{(\frac{p}{p-m},1)}\,d\tau.
\end{eqnarray*}
Since
\[
\frac{p}{p-m}>p'=\frac{p}{p-1}
\]
and
\[
\frac{d}{2\beta}
\left(\frac{1}{p'}-\frac{p-m}{p}\right)-1=0,
\]
Lemma \ref{Marcin:LemCha} gives
\begin{eqnarray*}
\|(E(u)-E(v))(t)\|_{(p,\infty)}
&\leq&
C\sup_{s>0}
\|f(u)(s)-f(v)(s)\|_{(p/m,\infty)}.
\end{eqnarray*}
Furthermore, by Lemma \ref{lem:Lipschitz}, we obtain
\begin{eqnarray*}
\|(E(u)-E(v))(t)\|_{(p,\infty)}
&\leq&
C\sup_{s>0}
\Bigl(
\|u(s)-v(s)\|_{(p,\infty)}
\bigl[
\|u(s)\|_{(p,\infty)}^{m-1}
+\|v(s)\|_{(p,\infty)}^{m-1}
\bigr]
\Bigr)
\\ &\leq& C\,\|u-v\|_X\bigl(\|u\|_X^{m-1}+\|v\|_X^{m-1}\bigr).
\end{eqnarray*}
Taking the supremum over $t>0$, we see that $E$ satisfies \eqref{Mar:mjyns} and \eqref{Mar:acuhgmk} in $X$; we denote by $C_p$ the larger of the two constants.
We are now in a position to apply Lemma \ref{Mar:dnjk}, which guarantees the existence of a unique fixed point $u\in B_X(2\varepsilon)$ of $\mathscr{F}$. In particular, $u$ satisfies the integral equation
\(
u=\mathscr{F}(u).
\)

It remains to verify that $u(t)\to u_0$ as $t\to0^+$ in the sense of distributions. Since $C_0^\infty(\mathbb R^{d})\subset L^{(p',1)}(\mathbb R^{d})$, we have
\begin{align*}
\bigl|\langle S_{\mathcal{H}}^\beta(t)u_0-u_0,\phi\rangle\bigr|
&=\bigl|\langle u_0,S_{\mathcal{H}}^\beta(t)\phi-\phi\rangle\bigr|\\
&\leq C\|u_0\|_{(p,\infty)}
\|S_{\mathcal{H}}^\beta(t)\phi-\phi\|_{(p',1)}
\longrightarrow 0
\end{align*}
as $t\to0^+$.

It remains to show that
\(
\langle E(u)(t),\phi\rangle\longrightarrow 0.
\)
To this end, applying Fubini's theorem and Hölder's inequality, we obtain
\begin{align*}
|\langle E(u)(t),\phi\rangle|
&\leq \int_0^t
\bigl\||u|^{m-1}u(s)\bigr\|_{(\frac{p}{m},\infty)}
\|S_{\mathcal{H}}^\beta(t-s)\phi\|_{(\frac{p}{p-m},1)}
\,ds\\
&\leq C\,\sup_{s>0}\|u(s)\|_{(p,\infty)}^m\,\int_0^t \|S_{\mathcal{H}}^\beta(t-s)\phi\|_{(\frac{p}{p-m},1)}
\,ds.
\end{align*}
Using the semigroup estimate \eqref{Marcin:metaphr} with equal exponents, $\|S_{\mathcal{H}}^\beta(t-s)\phi\|_{(\frac{p}{p-m},1)}\leq C\|\phi\|_{(\frac{p}{p-m},1)}$, we have 
\begin{eqnarray*}
|\langle E(u)(t),\phi\rangle| &\leq&
C\,t\,\sup_{s>0}\|u(s)\|_{(p,\infty)}^m\,\|\phi\|_{(\frac{p}{p-m},1)} \longrightarrow 0
\end{eqnarray*}
as $t\to0^+$. Combining this with the convergence of the linear term established above, we conclude that
\(
u(t)\longrightarrow u_0\) as \(t\to0^+\) in the sense of the distributions.

Furthermore, the continuous-dependence estimate in Lemma \ref{Mar:dnjk} implies that, for any two mild solutions $u$ and $v$ in $B_X(2\varepsilon)$ of \eqref{MSS:3:(4)} corresponding to initial data $u_0$ and $v_0$, respectively, we have
\begin{eqnarray*}
\|u-v\|_{X} &\leq&
\frac{1}{1-2^m C_p\varepsilon^{m-1}}\,\|S_{\mathcal{H}}^\beta(\cdot)(u_0-v_0)\|_{X}.
\end{eqnarray*}
Using the semigroup estimate in \eqref{Marcin:metaphr} with $q=p$, we obtain
\begin{equation*}
\|u-v\|_{X}
\leq
\frac{C'}{1-2^m C_p\varepsilon^{m-1}}
\|u_0-v_0\|_{(p,\infty)},
\end{equation*}
which is \eqref{contdep}.
\end{proof}
%%%%%%%%%%%%%%%%%%%%%%%%%%%%%%%%%%%%%%%%%%%%
Next, we show that the solution constructed above inherits additional integrability from the initial datum.
\begin{proof}[Proof of Theorem \ref{mar:cskh}(b)]
(b)(i)
Let
\(
u_0\in L^{(p,\infty)}(\mathbb R^{d})
\cap L^{(q,\infty)}(\mathbb R^{d}).
\)
We show that the corresponding mild solution satisfies
\(
u\in L^\infty\bigl((0,\infty);L^{(q,\infty)}(\mathbb R^{d})\bigr).
\)
To this end, consider the Picard iteration defined by
\[
u_1=S_{\mathcal{H}}^\beta(t)u_0,
\qquad
u_{j+1}=u_1+E(u_j),\quad j\geq 1.
\]
By the construction in part (a), we have
\[
u_j\longrightarrow u
\quad\text{in }L^\infty((0,\infty);L^{(p,\infty)}).
\]
To estimate the first iterate $u_1$, we apply the semigroup
estimate \eqref{Marcin:metaphr} to obtain
\[
\|u_1\|_{L^\infty((0,\infty);L^{(q,\infty)})}
\leq C\|u_0\|_{(q,\infty)},
\]
and hence
\[
\|u_{j+1}\|_{L^\infty((0,\infty);L^{(q,\infty)})}
\leq C\|u_0\|_{(q,\infty)}
+\|E(u_j)\|_{L^\infty((0,\infty);L^{(q,\infty)})}.
\]
On the other hand, part (a) ensures that
\begin{eqnarray} \label{Mar:rmmkmcn}
\sup_{t>0}\|u_{j}(t)\|_{(p,\infty)}
\leq 2\varepsilon,
\qquad j\geq 1.
\end{eqnarray}
Thus, using \eqref{nonl2}, we obtain
\[
\begin{aligned}
\|E(u_j)\|_{L^\infty((0,\infty);L^{(q,\infty)})}
&\leq C
\left(\sup_{t>0}\|u_j(t)\|_{(p,\infty)}\right)^{m-1}
\|u_j\|_{L^\infty((0,\infty);L^{(q,\infty)})}\\
&\leq C(2\varepsilon)^{m-1}
\|u_j\|_{L^\infty((0,\infty);L^{(q,\infty)})}.
\end{aligned}
\]
For this fixed $q$, use the smaller ball of part (a) with $\varepsilon=C'\delta_{p,q}$, where $C'$ is the linear bound of part (a). Uniqueness in the original ball identifies the two solutions. Choosing $\delta_{p,q}$ sufficiently small ensures that
\(
a=C(2\varepsilon)^{m-1}<1.
\)
Consequently, setting $K_q:=C\|u_0\|_{(q,\infty)}$, the preceding estimates yield
\begin{align*}
\|u_{j+1}\|_{L^\infty((0,\infty);L^{(q,\infty)})}
&\leq K_q
+a\|u_j\|_{L^\infty((0,\infty);L^{(q,\infty)})}.
\end{align*}
Set
\(
M_j=\|u_j\|_{L^\infty((0,\infty);L^{(q,\infty)})}.
\)
Since $M_1\leq K_q$, the recursive estimates yield
\[
\begin{aligned}
M_2&\leq K_q+aM_1
\leq K_q(1+a),\\
M_3&\leq K_q+aM_2
\leq K_q(1+a+a^2),\\
&\ \vdots\\
M_{j+1}&\leq K_q+aM_j
\leq K_q(1+a+a^2+\cdots+a^j).
\end{aligned}
\]
Summing the geometric
series gives
\[
M_{j+1}
\leq K_q\sum_{k=0}^{j}a^k
\leq \frac{K_q}{1-a}.
\]
Thus, the Picard iterates are uniformly bounded.

We next establish that the Picard sequence \(\{u_j\}\) is a Cauchy sequence in \(L^\infty((0,\infty);L^{(q,\infty)})\). To this end, set
\(
h_j=u_{j+1}-u_j.
\)
Using the recursive relation, we obtain
\begin{eqnarray*}
h_j
&=& E(u_j)-E(u_{j-1})
\\
&=&
\int_0^t S_{\mathcal{H}}^\beta(t-s) (f(u_j)(s)-f(u_{j-1})(s))\,\mathrm{d}s.
\end{eqnarray*}
Introducing the change of variables \(\tau=t-s\), we have
\begin{eqnarray}\label{Mar:ktsnmkau}
h_j
&=&
\int_0^t S_{\mathcal{H}}^\beta(\tau) (f(u_j)(t-\tau)-f(u_{j-1})(t-\tau))\,\mathrm{d}\tau.
\end{eqnarray}
Set 
\[
l_j(s,\cdot) =
\begin{cases}
u_j(t-s,\cdot), & 0<s<t,\\
0, & \text{otherwise}.
\end{cases}
\]
Thus, \eqref{Mar:ktsnmkau} takes the form
\begin{eqnarray}
h_j
&=&
\int_0^\infty S_{\mathcal{H}}^\beta(s) (f(l_j)(s)-f(l_{j-1})(s))\,\mathrm{d}s.
\end{eqnarray}
Taking the $L^{(q,\infty)}$-norm
on both sides and arguing exactly as in the proof of \eqref{nonl2} (duality and Lemma \ref{Marcin:LemCha}), with $r>1$ defined by $\frac1r=\frac{m-1}{p}+\frac1q$, we obtain
\begin{eqnarray*}
\|h_j\|_{(q,\infty)}
&=&
\left\|\int_0^\infty S_{\mathcal{H}}^\beta(s) (f(l_j)(s)-f(l_{j-1})(s))\,\mathrm{d}s\right\|_{(q,\infty)}
\\ &\leq&
C\sup_{t>0}
\|f(u_j)-f(u_{j-1})\|_{(r,\infty)}.
\end{eqnarray*}
Observe that the nonlinear function $f(v)=|v|^{m-1}v$ satisfies
\begin{eqnarray}
\label{Mar:giny}
|f(b_2)-f(b_1)|
\leq C\,|b_2-b_1|
\left(|b_2|^{m-1}+|b_1|^{m-1}\right),
\qquad b_1,b_2\in\mathbb R.
\end{eqnarray}
Consequently, we obtain 
\begin{eqnarray*}
\|h_j\|_{(q,\infty)}
 &\leq&
C\sup_{t>0} \|(|u_j|^{m-1}+|u_{j-1}|^{m-1}) |h_{j-1}| \|_{(r,\infty)}.
\end{eqnarray*}
Since
\(
\frac{1}{r}=\frac{m-1}{p}+\frac{1}{q},
\)
Hölder's inequality together with \eqref{Mar:rmmkmcn} yields
\begin{eqnarray*}
\|h_j\|_{(q,\infty)}
&\leq&
C\sup_{t>0} \left(\|u_j\|^{m-1}_{(p,\infty)}+\|u_{j-1}\|^{m-1}_{(p,\infty)} \right)\,\sup_{t>0} \|h_{j-1}\|_{(q,\infty)}
\\ &\leq&
2C\,(2\varepsilon)^{m-1}\,\sup_{t>0} \|h_{j-1}\|_{(q,\infty)}.
\end{eqnarray*}
Shrinking $\varepsilon$ (and hence $\delta_{p,q}$) if necessary, we may assume that $b:=2C(2\varepsilon)^{m-1}<1$; note that this smallness condition involves only $\varepsilon$, not $\|u_0\|_{(q,\infty)}$. Hence
\[
\|h_j\|_{L^\infty((0,\infty);L^{(q,\infty)})}
\leq b^{\,j-1}\|h_1\|_{L^\infty((0,\infty);L^{(q,\infty)})}
\longrightarrow 0
\qquad \text{as } j\to\infty,
\]
and $\sum_j\|h_j\|_{L^\infty((0,\infty);L^{(q,\infty)})}<\infty$.
It follows that $\{u_j\}$ is a Cauchy sequence in
$L^\infty((0,\infty);L^{(q,\infty)})$, and hence converges
to some function in this space. On the other hand, the
uniqueness of distributional limits ensures that this
function coincides with $u$. Consequently, we obtain
\(
u\in L^\infty\bigl((0,\infty);
L^{(p,\infty)}(\mathbb R^d)
\cap L^{(q,\infty)}(\mathbb R^d)\bigr).
\)

In this setting, for any \(r\) strictly between $p$ and $q$, choose
$\theta\in(0,1)$ satisfying
\[
\frac{1}{r}=\frac{1-\theta}{p}+\frac{\theta}{q}.
\]
The real interpolation identity for Lorentz spaces (with second indices $\infty,\infty$ and $r$) yields
\[
\bigl(L^{(p,\infty)},L^{(q,\infty)}\bigr)_{\theta,r}
=L^{(r,r)}=L^r,
\]
and hence $\|h\|_{r}\leq C\|h\|_{(p,\infty)}^{1-\theta}\|h\|_{(q,\infty)}^{\theta}$ for $h\in L^{(p,\infty)}\cap L^{(q,\infty)}$ \cite[Chapter 3]{bergh}. Applying this to $h=u(t)$ and taking the supremum over $t>0$, we obtain
\(
u\in L^\infty\bigl((0,\infty);L^r(\mathbb R^d)\bigr).
\) 

(b)(ii) Let $\alpha=\frac{2}{m-1}-\frac{d}{\beta q}$, where $\frac{d(m-1)}{2\beta}<q<\frac{dm(m-1)}{2\beta}$. We first estimate the linear term. By the semigroup estimate    
\eqref{Marcin:metaphr}, we obtain
\begin{equation*}
\begin{aligned}
\|S_{\mathcal H}^{\beta}(t)u_0\|_{(q,\infty)}
&\leq C t^{-\frac{d}{2\beta}\left(\frac1p-\frac1q\right)}
\|u_0\|_{(p,\infty)}\\
&=C t^{-\alpha/2}\|u_0\|_{(p,\infty)}.
\end{aligned}
\end{equation*}
To apply Lemma \ref{Mar:dnjk}, it suffices to verify that the
nonlinear term $E(u)$ satisfies properties \eqref{Mar:mjyns}
and \eqref{Mar:acuhgmk} in the space $X_q$. In fact, it is
enough to establish \eqref{Mar:mjyns}, since
\eqref{Mar:acuhgmk} can be proved analogously. As property
\eqref{Mar:mjyns} has already been established with respect
to the $X$-norm, it remains to verify in the norm
\(
\sup_{t>0}t^{\alpha/2}\|\cdot\|_{(q,\infty)}.
\)

For $0< s<t$, the semigroup estimate
\eqref{Marcin:metaphr} yields
\begin{equation}\label{Mar:bmtnmf}
\|S_{\mathcal H}^\beta(t-s)f(u(s))\|_{(q,\infty)}
\leq C(t-s)^{-\frac{d(m-1)}{2q\beta}}
\|u\|_{(q,\infty)}^m.
\end{equation}
From \eqref{Mar:bmtnmf}, one can conclude that
\begin{eqnarray*}
\|E(u)\|_{(q,\infty)} &\leq&
\int_0^t \|S_{\mathcal{H}}^\beta(t-s)
f(u(s))\|_{(q,\infty)}\,\mathrm{d}s
\\ &\leq&
C\,\int_0^t\,(t-s)^{-\frac{d(m-1)}{2q\beta}}
\|u(s)\|_{(q,\infty)}^m\,\mathrm{d}s.
\end{eqnarray*}
Set
\(
M_q:=\sup_{\tau>0}\tau^{\alpha/2}
\|u(\tau)\|_{(q,\infty)}.
\)
Then, for every $s>0$,
\(
\|u(s)\|_{(q,\infty)}^m
\leq M_q^m s^{-\frac{\alpha m}{2}}.
\)
Substituting this estimate into the preceding inequality, we obtain
\begin{eqnarray*}
\|E(u)\|_{(q,\infty)} &\leq&
C\, M_q^m \,\int_0^t\,(t-s)^{-\frac{d(m-1)}{2q\beta}}\,s^{-\frac{\alpha m}{2}} \mathrm{d}s
\\ &\leq&
C\,t^{-\alpha/2}\, \left(\sup_{\tau>0}\tau^{\alpha/2}
\|u\|_{(q,\infty)}\right)^m.
\end{eqnarray*}
Here $p/q<1$ and $\alpha m/2<1$ by $p<q<mp$, so the time integral is finite at both endpoints. Applying Lemma \ref{Mar:dnjk} in $X_q$ with radius at most $2\varepsilon$ identifies this fixed point with the solution of part (a).
\end{proof}
%%%%%%%%%%%%%%%%%%%%%%%%%%%%%%%%%%%%%%%%%%%%%%%%%%%%%%%%%%
The decay estimates are obtained by combining part (b) with Lemma \ref{Mar:PnaLCgh}.
\begin{proof}[Proof of Theorem \ref{mar:cskh}(c)]
By the semigroup estimate \eqref{Marcin:metaphr}, we obtain
\begin{eqnarray*}
\sup_{t>0} t^{\frac{d}{2\beta}\left(\frac1w-\frac1r\right)}\,\|S_{\mathcal{H}}^\beta(t)u_0\|_{(r,\infty)}
\leq
C 
\|u_0\|_{(w,\infty)}.
\end{eqnarray*}
Since \(u_0\in L^{(p,\infty)}\cap L^{(w,\infty)}\) with $\frac{d}{d-2\beta}<w<\infty$, and $\|u_0\|_{(p,\infty)}<\delta_{p,w}$, part (b)(i) (applied with $q$ replaced by $w$) shows that the solution \(u(t)\) satisfies the uniform bound
\[
\sup_{t>0}\|u(t)\|_{(w,\infty)}<\infty.
\]
To complete the proof of Theorem \ref{mar:cskh}(c), it suffices to establish an appropriate estimate for the nonlinear term in the norm
\(
\sup_{t>0}t^{\frac{d}{2\beta}\left(\frac{1}{w}-\frac{1}{r}\right)}
\|\cdot\|_{(r,\infty)}.
\)
By applying Lemma \ref{Mar:PnaLCgh}, we can bound this in terms of
\(
\sup_{t>0}t^{\frac{\alpha}{2}}\|u(t)\|_{(q,\infty)}\)
and
\(
\sup_{t>0}\|u(t)\|_{(w,\infty)}.
\)
Consequently, the desired conclusion follows.
\end{proof}
%%%%%%%%%%%%%%%%%%%%%%%%%%%%%%%%%%%%%%%%%%%%%%%%%%%%%%%%%%%
Finally, we prove uniqueness among bounded solutions that have additional $L^{(q,\infty)}$-integrability.
\begin{proof}[Proof of Theorem \ref{mar:cskh}(d)]
To establish uniqueness, let $u$ and $v$ be two mild solutions
belonging to
\(
L^\infty\bigl((0,\infty);
L^{(p,\infty)}(\mathbb{R}^{d})
\cap L^{(q,\infty)}(\mathbb{R}^{d})\bigr),
\)
with the same initial datum $u_0$, where $p<q<\infty$. Set
\(
M:=\sup_{t>0}\|u(t)\|_{(q,\infty)}+\sup_{t>0}\|v(t)\|_{(q,\infty)}<\infty.
\)
Then, we have
\begin{eqnarray*}
\|u(t)-v(t)\|_{(p,\infty)}
&\leq& \int_0^t
\|S_{\mathcal{H}}^\beta(t-s)[f(u(s))-f(v(s))]\|_{(p,\infty)}\,ds.
\end{eqnarray*}
Choosing $r$ such that
\(
\frac{1}{r}=\frac{m-1}{q}+\frac{1}{p}
\)
(note that $r>1$, since $\frac1r<\frac{m}{p}<1$, and $q/(m-1)>p/(m-1)>1$), and applying the semigroup estimate in \eqref{Marcin:metaphr},
we obtain
\begin{eqnarray*}
\|u(t)-v(t)\|_{(p,\infty)}
&\leq&
C \int_0^t (t-s)^{-\frac{d}{2\beta}
\left(\frac{1}{r}-\frac{1}{p}\right)}\|f(u(s))-f(v(s))\|_{(r,\infty)}\,ds.
\end{eqnarray*}
%%%%%%%%%%%%%%%%%%%%%%%%%%%%%%%%%%%%%%%%%%%%%%%%%%%%%%%%
Using the estimate in \eqref{Mar:giny} together with Hölder's
inequality, we have
\begin{eqnarray*}
&&\|u(t)-v(t)\|_{(p,\infty)}
\\ &\leq&
C \int_0^t (t-s)^{-\frac{d}{2\beta}
\left(\frac{1}{r}-\frac{1}{p}\right)}\|u(s)-v(s)\|_{(p,\infty)}\left( \|u(s)\|_{(q,\infty)}^{m-1}+\|v(s)\|_{(q,\infty)}^{m-1}\right)\,ds
\\ &\leq&
2C\,M^{m-1}
\int_0^t (t-s)^{-\frac{p}{q}}\,\|u(s)-v(s)\|_{(p,\infty)}\,ds,
\end{eqnarray*}
where we used $\frac{d}{2\beta}\left(\frac{1}{r}-\frac{1}{p}\right)=\frac{d(m-1)}{2\beta q}=\frac{p}{q}<1$.
Since $s\mapsto\|u(s)-v(s)\|_{(p,\infty)}$ is bounded and the kernel $(t-s)^{-p/q}$ is integrable, the singular Gronwall lemma \cite[Lemma 7.1.1]{Henry} yields
$\|u(t)-v(t)\|_{(p,\infty)}=0$ for every $t>0$. Hence, $u=v$, which establishes the
uniqueness of the solution.
\end{proof}
%%%%%%%%%%%%%%%%%%%%%%%%%%%%%%%%%%%%%%%%%%%%%%%%%%%%%%%%%%
We conclude with the qualitative properties stated in Theorem \ref{Mar:ossr}, which follow from the positivity and the rotation invariance of the kernel $K^\beta_t$.
\begin{proof}[Proof of Theorem \ref{Mar:ossr}]
(a) Since $K_t^\beta(x,y)$ is a nonnegative kernel, it
follows from \eqref{Mar:dtk} that
$S_{\mathcal{H}}^\beta(t)u_0$ is nonnegative. Consider the Picard
iteration defined by
\[
u_1=S_{\mathcal{H}}^\beta(t)u_0,
\qquad
u_{j+1}=u_1+E(u_j),\quad j\geq 1.
\]
If $u_j\geq0$, then $f(u_j)=u_j^m\geq0$, so $E(u_j)\geq0$ by the positivity of the kernel, and hence $u_{j+1}\geq0$. By induction,
each $u_j$ is nonnegative. Since
$u_j\to u$ in $L^\infty((0,\infty);L^{(p,\infty)})$, for each $t>0$ we have $u_j(t)\to u(t)$ in measure, hence a subsequence converges almost everywhere, and therefore $u(t)\geq0$ almost everywhere. This establishes the assertion.

(b) To establish this assertion, it suffices to verify the following
two properties:
\begin{enumerate}
    \item[(i)] If $\phi$ is invariant under the action of
    $\mathcal{A}$, then $S_{\mathcal{H}}^\beta(t)\phi$ is also
    invariant under this action.

    \item[(ii)] If $u$ is invariant under the action of
    $\mathcal{A}$, then $E(u)$ retains the same invariance.
\end{enumerate}
To prove (i), we first observe that, since \(A\) is an orthogonal matrix, it preserves the Euclidean norm; that is, \(|Ax|=|x|\) for every \(x\in\mathbb{R}^d\). Consequently,
\(
K_t(Ax,Ay)=K_t(x,y).
\)
It then follows from \eqref{Mar:kmkmrmmm} that
\(
K_t^\beta(Ax,Ay)=K_t^\beta(x,y).
\)
Now, by \eqref{Mar:dtk}, we have
\[
[S_{\mathcal{H}}^\beta(t)\phi](Ax)
=\int_{\mathbb{R}^d}K_t^\beta(Ax,y)\phi(y)\,dy.
\]
Introducing the change of variables \(y=Ay'\), we obtain
\begin{align*}
[S_{\mathcal{H}}^\beta(t)\phi](Ax)
&=\int_{\mathbb{R}^d}K_t^\beta(Ax,Ay')\phi(Ay')\,dy'\\
&=\int_{\mathbb{R}^d}K_t^\beta(x,y')\phi(y')\,dy' \,\,=\,\,[S_{\mathcal{H}}^\beta(t)\phi](x). 
\end{align*}
For (ii), if $u(s)$ is invariant for every $s$, then so is $f(u(s))=|u(s)|^{m-1}u(s)$, and by (i) so is $S_{\mathcal{H}}^\beta(t-s)f(u(s))$; integrating in $s$ shows that $E(u)(t)$ is invariant. Consequently, all Picard iterates $u_j$ are invariant, and since invariance is preserved under convergence in $L^{(p,\infty)}$ (via almost everywhere convergence of a subsequence), the limit $u(t)$ is invariant as well.
\end{proof}
%%%%%%%%%%%%%%%%%%%%%%%%%%%%%%%%%%%%%%%%%%%%
Finally, we prove Theorem \ref{thm:fullrange}, which covers the full range $p>1$.
\begin{proof}[Proof of Theorem \ref{thm:fullrange}]
Throughout the proof we write $\lambda=\lambda_\beta$, and we set $W(t)=\min\{t,1\}^{\alpha/2}e^{\lambda t}$, $\omega(t)=W(t)^{-1}$ and
\[
\kappa_q:=\frac{d}{2\beta}\Bigl(\frac{m}{q}-\frac1q\Bigr)=\frac{p}{q},
\qquad
\kappa_p:=\frac{d}{2\beta}\Bigl(\frac{m}{q}-\frac1p\Bigr).
\]
The choice $\max\{p,m\}<q<mp$ gives $1<\frac qm<p<q$, $0<\kappa_q<1$, $0<\kappa_p<1$ and $\frac{\alpha m}{2}<1$; moreover, a direct computation shows that
\begin{equation}\label{eq:kato-exp}
1-\kappa_q-\frac{\alpha m}{2}=-\frac{\alpha}{2},
\qquad
1-\kappa_p-\frac{\alpha m}{2}=0 .
\end{equation}
Let $Z$ be the Banach space of all jointly measurable $u(t,x)$ (with sections identified as in Definition \ref{espX}) with $\|u\|_Z<\infty$.

For $b\in\{p,q\}$, let $M_b(\tau)$ denote the norm of $S_{\mathcal H}^\beta(\tau)$ from $L^{(q/m,\infty)}$ to $L^{(b,\infty)}$. By Theorem \ref{HO:TTBa} and Lemma \ref{lem:explorentz}(ii) (recall $1<\frac qm<p<q$),
$M_b(\tau)\leq C\tau^{-\kappa_b}$ for $\tau>0$ and $M_b(\tau)\leq Ce^{-\lambda\tau}$ for $\tau\geq1$. We claim that
\begin{equation}\label{eq:Jb}
J_b(t):=\int_0^tM_b(t-s)\,\omega(s)^m\,ds\leq
\begin{cases}C\,\omega(t), & b=q,\\ C\,e^{-\lambda t}, & b=p,\end{cases}
\qquad t>0.
\end{equation}
If $t\leq2$, then $\omega(s)^m\leq Cs^{-\alpha m/2}$ for $s\leq t$, and \eqref{eq:kato-exp} gives
$J_b(t)\leq C\int_0^t(t-s)^{-\kappa_b}s^{-\alpha m/2}ds=C\,t^{1-\kappa_b-\alpha m/2}$, which is $Ct^{-\alpha/2}\leq C\omega(t)$ for $b=q$ and $C\leq Ce^{-\lambda t}$ for $b=p$. If $t>2$, we split the integral at $s=t-1$. On $[t-1,t]$ we have $\omega(s)^m\leq e^{-m\lambda(t-1)}$, so this part is at most $\frac{C}{1-\kappa_b}e^{m\lambda}e^{-m\lambda t}\leq Ce^{-\lambda t}$. On $[0,t-1]$ we have $t-s\geq1$, so this part is at most
\[
Ce^{-\lambda t}\Bigl(\int_0^1 e^{\lambda s}s^{-\alpha m/2}e^{-m\lambda s}\,ds+\int_1^{\infty}e^{-(m-1)\lambda s}\,ds\Bigr)\leq Ce^{-\lambda t}.
\]
Since $\omega(t)=e^{-\lambda t}$ for $t\geq1$, this proves \eqref{eq:Jb}.

For the linear term, Theorem \ref{HO:TTBa} (for $t\leq1$) and Lemma \ref{lem:explorentz}(ii) (for $t\geq1$) give $\|S_{\mathcal H}^\beta(\cdot)u_0\|_Z\leq C_1\|u_0\|_{(p,\infty)}$, while Lemma \ref{lem:explorentz}(i) gives $\|S_{\mathcal H}^\beta(t)u_0\|_{(p,\infty)}\leq Ce^{-\lambda t}\|u_0\|_{(p,\infty)}$. For the nonlinear term, Remark \ref{ob} (with $\frac qm>1$) yields
$\|f(u(s))\|_{(q/m,\infty)}\leq C\|u(s)\|^m_{(q,\infty)}\leq C\|u\|_Z^m\,\omega(s)^m$, and therefore, by \eqref{eq:Jb},
\begin{equation}\label{eq:EZ}
\|E(u)(t)\|_{(q,\infty)}\leq C\|u\|_Z^m\,\omega(t)
\quad\text{and}\quad
\|E(u)(t)\|_{(p,\infty)}\leq C\|u\|_Z^m\,e^{-\lambda t}
\end{equation}
for all $t>0$.
In particular $\|E(u)\|_Z\leq C_2\|u\|_Z^m$. Using Lemma \ref{lem:Lipschitz} with $r=q$ (recall $m<q$) instead of Remark \ref{ob}, we obtain in the same way
$\|E(u)-E(v)\|_Z\leq C_2\|u-v\|_Z(\|u\|_Z^{m-1}+\|v\|_Z^{m-1})$.

Choose $\varepsilon_Z>0$ with $2^mC_2\varepsilon_Z^{m-1}<1$ and $\delta\leq\varepsilon_Z/C_1$. Lemma \ref{Mar:dnjk} yields a unique fixed point $u$ of $\mathscr F$ in the closed ball of radius $2\varepsilon_Z$ of $Z$, and its continuous-dependence estimate (with $\widetilde y=0$) gives $\|u\|_Z\leq C\|u_0\|_{(p,\infty)}$. By Step 2 and \eqref{eq:EZ},
\begin{align*}
\|u(t)\|_{(p,\infty)}&\leq\|S_{\mathcal H}^\beta(t)u_0\|_{(p,\infty)}+\|E(u)(t)\|_{(p,\infty)}\\
&\leq C e^{-\lambda t}\bigl(\|u_0\|_{(p,\infty)}+\|u\|_Z^m\bigr)\leq Ce^{-\lambda t}\|u_0\|_{(p,\infty)} ,
\end{align*}
so that $u\in X$. Concerning the initial datum, $S_{\mathcal H}^\beta(t)u_0\to u_0$ in the sense of distributions exactly as in the proof of Theorem \ref{mar:cskh}(a). Moreover, for $\phi\in C_0^\infty(\mathbb R^d)$, Proposition \ref{Mar:tkk} and Theorem \ref{HO:TTBa} (with equal exponents) give
\begin{align*}
|\langle E(u)(t),\phi\rangle|&\leq\int_0^t\|f(u(s))\|_{(q/m,\infty)}\,\|S_{\mathcal H}^\beta(t-s)\phi\|_{((q/m)',1)}\,ds\\
&\leq C\|u\|_Z^m\|\phi\|_{((q/m)',1)}\int_0^ts^{-\alpha m/2}\,ds\longrightarrow0
\end{align*}
as $t\to0^+$, because $\frac{\alpha m}{2}<1$. This proves (i) and (ii).

For (iii), the Picard iterates $u_1=S_{\mathcal H}^\beta(\cdot)u_0$, $u_{j+1}=u_1+E(u_j)$ are nonnegative and converge to $u$ in $Z$; hence $u\geq0$ as in the proof of Theorem \ref{Mar:ossr}(a). If moreover $u_0\not\equiv0$, then $f(u)\geq0$, and the positivity of the kernel gives $E(u)(t)\geq0$, that is, $u(t)\geq S_{\mathcal H}^\beta(t)u_0$. Let $h_0(x)=e^{-|x|^2/2}$, so that $\mathcal H h_0=dh_0$ and therefore $S_{\mathcal H}^\beta(t)h_0=e^{-\lambda t}h_0$. Since $h_0>0$ belongs to $L^{(p',1)}$, \eqref{HO:THAK} and Proposition \ref{Mar:tkk} give
\begin{align*}
C\|h_0\|_{(p',1)}\|u(t)\|_{(p,\infty)}&\geq\langle u(t),h_0\rangle\geq\langle S_{\mathcal H}^\beta(t)u_0,h_0\rangle\\
&=\langle u_0,S_{\mathcal H}^\beta(t)h_0\rangle=e^{-\lambda t}\langle u_0,h_0\rangle,
\end{align*}
and $\langle u_0,h_0\rangle>0$. This proves (iii).

\end{proof}
%%%%%%%%%%%%%%%%%%%%%%%%%%%%%%%%%%%%%%%%%%%%%%%%%%%%%%%%%%%%%%%%%%%%%%%%%%%%%%%%%%%%%%%%%%%%%%%%%%%%%%%%%%%%%%%%%%%%%%%%%%%%%%%%%%%%%%%%%%%%%%%%%%%%%%%%%%%%%%%%%%%%%%%%%%%%%%%%%%%%%%%%%%%%%%%%%%%%%%%%%%%%%%%%%
\vspace{12pt}\noindent
\section*{Data availability}
No data were generated or analyzed in this study.

\section*{Conflict of interest}
The authors declare no conflicts of interest.

\section*{Author contributions}  All the authors contributed equally to the conception of the study, the development of the theoretical results, and the writing of the manuscript. All the authors read and approved the final
version of the manuscript.

\section*{Funding} The AM research is supported by the University Grants Commission (UGC), Grant No. 211610017717, New Delhi, India. AP research is supported by  NBHM project no. 2026RPMS00000211.

\section*{AI Declaration}
During the preparation of this manuscript, ChatGPT (OpenAI) was used
solely for grammatical correction and language improvement.

%%%%%%%%%%%%%%%%%%%%%%%%%%%%%%%%%%%%%%%%%%%%%%%%%%%%%%%%%%%%%%%%%%%%%%%%%%%%%%%%%%%%%%%%%%%%%%%%%%%%%%%%%%%%%%%%%%%%%%%%%%%%%%%%%%%%%%%%%%%%%%%%%%%%%%%%%%%%%%%%%%%%%%%%%%%%%%%%%%%%%%%%%%%%%%%%%%%%%%%%%%%%%%%%

\end{document}